\documentclass[11pt,letterpaper]{article}
\usepackage[margin=1in]{geometry}
\usepackage{amsmath,amssymb,amsthm,bm}
\usepackage{graphicx,booktabs,array}
\usepackage[section]{algorithm}
\usepackage[hidelinks]{hyperref}

\numberwithin{equation}{section}
\newtheorem{theorem}{Theorem}[section]
\newtheorem{proposition}[theorem]{Proposition}
\newtheorem{corollary}[theorem]{Corollary}
\newtheorem{assumption}[theorem]{Assumption}
\theoremstyle{remark}
\newtheorem{remark}[theorem]{Remark}

\newcommand{\uvec}{\bm u}
\newcommand{\vvec}{\bm v}
\newcommand{\wvec}{\bm w}
\newcommand{\fvec}{\bm f}
\newcommand{\Div}{\nabla\!\cdot}
\newcommand{\dt}{D_\tau}

\newcommand{\norm}[1]{\|#1\|}
\newcommand{\R}{\mathbb R}
\newcommand{\eps}{\varepsilon}
\newcommand{\X}{\bm X}
\newcommand{\E}{\mathcal E}
\newcommand{\T}{\mathcal T}

\newcommand{\Pst}{\mathrm{P}_{\mathrm{st}}}
\newcommand{\Qst}{\mathrm{Q}_{\mathrm{st}}}
\title{Artificial compressibility for the Navier--Stokes equations: parameter-robust estimates and divergence compatible POD pressure evolution}
\author{Rihui Lan\thanks{School of Mathematical Sciences \& Laboratory of Marine Mathematics, Ocean University of China, Qingdao, Shandong 266100, China. Also affiliated with Laboratory of Marine Mathematics, Ocean University of China, Qingdao, Shandong 266100, China
  (\href{mailto:lanrihui@ouc.edu.cn}{\nolinkurl{lanrihui@ouc.edu.cn}}). R. Lan's work is partially supported by the National Natural Science Foundation of China under grant 12301531, the Shandong Provincial Youth Innovation Project under grant 2024KJN057, and the Shandong Provincial Natural Science Fund for Excellent Young Scientists Fund Program (Overseas) under grant 2023HWYQ-064.}
  \and Junyue Wang\thanks{School of Mathematical Sciences, Ocean University of China, Qingdao, Shandong 266100, China
  (\href{mailto:wangjunyue@stu.ouc.edu.cn}{\nolinkurl{wangjunyue@stu.ouc.edu.cn}}).}
  \and Jorge Reyes\thanks{Corresponding author. Department of Mathematics, Texas State University, San Marcos, TX 78666, USA
  (\href{mailto:JReyes@txstate.edu}{\nolinkurl{JReyes@txstate.edu}}).}}
\date{}
\hypersetup{pdftitle={Artificial compressibility for the Navier--Stokes equations: parameter-robust estimates and divergence-compatible POD pressure evolution},pdfauthor={Rihui Lan, Junyue Wang, and Jorge Reyes}}
\begin{document}
\maketitle

\begin{abstract}
We derive parameter-robust energy estimates for a grad-div stabilized artificial compressibility discretization of the Navier--Stokes equations and its proper orthogonal decomposition (POD) model. With Stokes-projected initial data and the stated regularity and resolution conditions, the full-order energy error is $O(h^2+\tau+\eps)$ with a constant independent of viscosity $\nu$ and artificial compressibility $\eps$.
The divergences of the retained velocity modes span the pressure increments, so the POD model evolves the complete initial pressure without a separate pressure POD. Under uniform bounds on the discrete velocity and its POD projection and a local time step restriction, the reduced stability factor is independent of $\nu$ and $\eps$. A divergence-free start, compatible initial pressure and additional regularity and resolution conditions yield a uniform unweighted bound on the full-order pressure time derivative. For exact POD of equally weighted, uncentered snapshots at every training level, the pressure update then gives $\T_D/\eps\le C_p\eps\rho_R$, where $\rho_R$ is the discarded fraction of training divergence energy. This tail contributes at most $O(\sqrt{\eps\rho_R})$ to the training error norm with $\sqrt{\eps}$-weighted pressure.
Manufactured solutions test the convergence rates and the tail identity. In independent prediction of a three-dimensional cylinder wake at $Re=100$, a 20-mode model gives relative velocity and pressure errors of $0.217\%$ and $3.235\%$ against the full-order trajectory on $(7,10]$.
\end{abstract}
\noindent\textbf{Keywords.} Artificial compressibility, Scott--Vogelius finite elements, Grad-div stabilization, Proper orthogonal decomposition, Pressure evolution, Parameter-explicit error estimates

\noindent\textbf{Mathematics Subject Classification.} 65M15, 65M60, 76D05

\section{Introduction}
The unsteady incompressible Navier--Stokes equations express conservation of momentum and mass for a viscous fluid. On the space--time domain $\Omega\times(0,T]$, the velocity $\uvec$ and pressure $p$ of a fluid with unit density satisfy
\begin{equation}\label{eq:NS}
\uvec_t-\nu\Delta\uvec+(\uvec\cdot\nabla)\uvec+\nabla p=\fvec,
\qquad \Div\uvec=0.
\end{equation}
Here $\nu>0$ is the kinematic viscosity and $\fvec$ is the prescribed body force per unit mass. The pressure gradient enters the momentum balance, and the pressure adjusts so that the velocity remains divergence free. Pressure also contributes to the normal traction on a solid surface and hence to the drag and lift on an immersed body.

The divergence constraint provides no evolution equation for pressure. In a mixed discretization, enforcing it leads to a coupled velocity--pressure system at each time step. Chorin's artificial compressibility (AC) method~\cite{chorin} replaces the constraint by $\eps p_t+\Div\uvec=0$, where $\eps>0$ controls the perturbation of incompressibility. This relation permits a velocity solve followed by a pressure update~\cite{decaria-cmame}. Recent developments include high-order time stepping~\cite{guermond-minev} and a low cost second-order scheme~\cite{li-wu-li}, and variable-density formulations are treated in~\cite{cappanera-giordano}. In the backward Euler scheme considered here, each pressure increment is $-(\tau/\eps)\Div\uvec_h^n$, where $\tau$ is the time step.

We seek weighted error estimates for both the full and reduced models as the Reynolds number increases and $\eps$ decreases. At full order, absorbing convection errors into viscous dissipation can introduce inverse powers of $\nu$. Eliminating pressure supplies a grad-div coefficient $\tau/\eps$, but this coefficient vanishes under time refinement at fixed $\eps$. An independent penalty $\mu>0$ provides divergence control in both regimes. Related grad-div analyses cover mixed finite elements~\cite{olshanskii-reusken,neilan-zytoon,burman-linke} and a Crank--Nicolson AC scheme~\cite{chen}. The divergence constraint and pressure robustness in mixed methods are surveyed in~\cite{john-linke}. 

At reduced order, proper orthogonal decomposition (POD) selects modes by their contribution to velocity energy~\cite{kunisch,benner}, whereas the AC pressure update depends on their divergence. Work on velocity POD has examined grad-div stabilization and convection~\cite{novo,garcia-jcam,garcia-cmame}, including variational multiscale stabilization~\cite{iliescu-wang}. Pressure treatments include Poisson solves and supremizer/inf-sup arguments or least-squares recovery~\cite{kean,azaiez,temellini}, and pressure estimates are available for velocity bases enriched with time derivatives~\cite{garcia-pressure}. DeCaria et al.~\cite[Theorem~5.11]{decaria} evolve pressure in an \emph{independently trained} POD space and obtain a projection term proportional to $\alpha^2/\eps$, where $\alpha$ measures the alignment of the velocity divergence and pressure spaces. Our initial energy estimate also introduces a factor $1/\eps$ when the discarded velocity divergence is paired with the pressure error, which carries weight $\sqrt{\eps}$. Using the AC update and a uniform bound on the discrete pressure time derivative, we show that the training divergence tail is $O(\eps^2)$ under the assumptions below. Its contribution to the squared error bound is therefore $O(\eps)$.

Our primary contributions are twofold.
\begin{enumerate}
\item \emph{Parameter-robust estimates at full and reduced order.}
Grad-div dissipation controls the nonlinear error at both levels. The full-order weighted energy bound is uniform in $\nu$ and $\eps$ under the hypotheses of Theorem~\ref{thm:fom}. For the POD error relative to the full-order trajectory, the stability factor is also uniform under the discrete velocity bounds and time step condition of Theorem~\ref{thm:rom}. The only remaining explicit inverse power of either parameter occurs in the divergence tail $\T_D/\eps$.

\item \emph{Divergence-compatible POD pressure evolution.}
The retained velocity modes determine the pressure increment space through their divergences. Starting from the full initial pressure, the velocity solve and pressure update remain sequential \emph{without a separate pressure POD}. For exact POD of the complete, equally weighted, uncentered training ensemble, temporal orthogonality relates the discarded divergence to time differences of the full-order pressure. With compatible initialization, Theorem~\ref{thm:pressure-derivative-uniform} bounds these differences uniformly in the unweighted norm. The $1/\eps$-weighted training tail is then bounded by $C_p\eps$ times the discarded fraction of divergence energy, independently of $\alpha$ (Corollary~\ref{cor:pressure-relative-tail}).
\end{enumerate}

The rest of paper is structured as follows. Section~\ref{prelim} introduces the finite-element and POD spaces, and Section~\ref{sect:method} derives the velocity solve and pressure update. Section~\ref{sect:analysis} establishes the full-order error bound and estimates the POD divergence tail on the training interval. Section~\ref{NumExp} tests these estimates with two-dimensional manufactured solutions, then examines velocity and pressure prediction in a three-dimensional cylinder wake. Section~\ref{conclusion} discusses the implications for pressure prediction.

\section{Preliminaries}\label{prelim}
Let $\Omega\subset\R^d$, $d=2$ or $3$, be bounded and connected. In the analysis of~\eqref{eq:NS}, the prescribed initial velocity is divergence free, $\uvec=0$ on $\partial\Omega$, and $\int_\Omega p\,dx=0$. The cylinder benchmark in Section~\ref{sec:three-dimensional} uses the fixed lifting of Remark~\ref{rem:fixed-lifting} for its prescribed inlet velocity. Write $\X=H_0^1(\Omega)^d$, $M=L_0^2(\Omega)$, $t_n=n\tau$ and $\dt v^n=(v^n-v^{n-1})/\tau$. Inner products and unsubscripted norms are in $L^2(\Omega)$. We use the skew-symmetric convection form
\begin{equation}\label{eq:skew}
 c(\wvec,\uvec,\vvec)=\tfrac12\bigl(((\wvec\cdot\nabla)\uvec,\vvec)-((\wvec\cdot\nabla)\vvec,\uvec)\bigr)
 =((\wvec\cdot\nabla)\uvec,\vvec)+\tfrac12((\Div \wvec)\uvec,\vvec)
\end{equation}
which satisfies $c(\wvec,\vvec,\vvec)=0$~\cite{layton}.

\subsection{Divergence lifting and the Stokes projection}\label{sm:projections}
On a shape regular, quasi-uniform barycentric refinement, take a Scott--Vogelius pair $(\X_h,M_h)\subset\X\times M$ with $\Div\X_h=M_h$ and a mesh-independent inf-sup constant $\beta_0>0$~\cite{scott-vogelius,guzman}. For any $q_h\in M_h$, let $L_hq_h$ be the discrete velocity of minimum $H^1$ seminorm with divergence $q_h$. Inf-sup stability and the finite-element inverse inequality give
\begin{equation}\label{eq:lift}
 \Div L_hq_h=q_h,\qquad \|L_hq_h\|_{H^1}\le C\|q_h\|,\qquad
 \|L_hq_h\|_{W^{1,\infty}}\le Ch^{-d/2}\|q_h\|.
\end{equation}
Let $V$ and $V_h$ be the divergence-free subspaces of $\X$ and $\X_h$. For $(\wvec,r)\in V\times M$, its Stokes projection $(\Pst \wvec,\Qst r)\in V_h\times M_h$ satisfies
\[
 \nu(\nabla(\wvec-\Pst \wvec),\nabla \vvec_h)-(r-\Qst r,\Div \vvec_h)=0
 \qquad(\vvec_h\in\X_h).
\]
The velocity projection is the Ritz projection on $V_h$ and the pressure component depends on the pair $(\wvec,r)$. We also use the elementwise pressure interpolant $I_h$ corrected to zero mean. The pressure component of the projection and the interpolant enter the full-order lifting argument.

Testing Stokes orthogonality against a general discrete velocity and taking the discrete inf-sup supremum gives
\begin{equation}\label{eq:stokes-pressure-correction}
\|r-\Qst r\|
\le C\left(\inf_{q_h\in M_h}\|r-q_h\|
            +\nu\|\nabla(\wvec-\Pst \wvec)\|\right).
\end{equation}
For $q\in H^2(\Omega)\cap M$, the mean corrected $I_h$ satisfies
\begin{equation}\label{eq:pressure-interpolation}
\begin{aligned}
&\|q-I_hq\|\le Ch^2\|q\|_{H^2},\quad \|I_hq\|\le C\bigl(\|q\|+h^2\|q\|_{H^2}\bigr).
\end{aligned}
\end{equation}
The mean correction ensures that $I_hq\in M_h$, so its divergence
lifting is well defined.

\begin{assumption}\label{ass:reg}
The solution and its time derivatives needed below are smooth on $[0,T]$.
The Stokes projection of $(\uvec,p)$ satisfies, uniformly in time,
\[
\begin{aligned}
&\norm{\uvec-\Pst\uvec}_{H^1}
 +\norm{\uvec_t-\Pst\uvec_t}_{H^1}\le C_Ah^2,\\
&\norm{p-\Qst p}+\norm{p_t-\Qst p_t}\le C_Ah^2,\qquad
 \norm{\Pst\uvec}_{W^{1,\infty}}\le C_A.
\end{aligned}
\]
The quantities $\norm{\uvec}_{W^{1,\infty}}$,
$\norm{\uvec_t}_{H^1}$, $\norm{\uvec_{tt}}$, $\norm{p_t}_{H^2}$, and
$\norm{p_{tt}}_{H^2}$ are bounded by $C_A$. The notation $\Qst p_t$
refers to the Stokes projection of $(\uvec_t,p_t)$.
We consider $0<h\le1$, $0<\nu\le1$, $0<\eps\le1$, and
$0<\mu_0\le\mu\le\mu_1$.
\end{assumption}
All parameter-uniform statements concern families with common regularity bounds, on a fixed domain represented exactly by the mesh. Constants may depend on $T,\beta_0^{-1},\mu_0^{-1},\mu_1$ and the domain and mesh regularity.

\subsection{Proper orthogonal decomposition}
For the construction of a velocity POD basis from finite-element snapshots, see Kean and Schneier~\cite[Section~3]{kean}.
For training snapshots $\{\uvec_h^{n_j}\}_{j=1}^{N_s}$, define the $L^2$ covariance operator $\mathcal K \vvec=N_s^{-1}\sum_j(\vvec,\uvec_h^{n_j})\uvec_h^{n_j}$. Let $\lambda_i$ and $\bm{\phi}_i$ be its positive eigenvalues and orthonormal eigenfunctions. Set $\X_R=\operatorname{span}\{\bm{\phi}_1,\ldots,\bm{\phi}_R\}$ and let $P_R$ be its $L^2$ projector.

For exact POD, the training identities are
\begin{equation*}
\frac1{N_s}\sum_j\norm{(I-P_R)\uvec_h^{n_j}}^2=\sum_{i>R}\lambda_i,
\qquad
\frac1{N_s}\sum_j\norm{\nabla(I-P_R)\uvec_h^{n_j}}^2=\sum_{i>R}\lambda_i\norm{\nabla\bm{\phi}_i}^2.
\end{equation*}
The gradient weight on each omitted mode can slow the decay of the second tail. For bases computed by randomized POD, we measure the projection residual directly.

\section{Artificial-compressibility and POD formulations}\label{sect:method}
\subsection{Full-order time stepping}\label{sect:beacm}
Given $(\uvec_h^0,p_h^0)$, find $(\uvec_h^n,p_h^n)\in\X_h\times M_h$ such that
\begin{subequations}\label{eq:fom}
\begin{align}
&(\dt\uvec_h^n,\vvec_h)+\nu(\nabla\uvec_h^n,\nabla\vvec_h)
  +c(\uvec_h^{n-1},\uvec_h^n,\vvec_h)\notag\\
&\qquad\qquad\qquad +\mu(\Div\uvec_h^n,\Div\vvec_h)
  -(p_h^n,\Div\vvec_h)=(\fvec^n,\vvec_h),\\
&\eps(\dt p_h^n,q_h)+(\Div\uvec_h^n,q_h)=0.
\end{align}
\end{subequations}
Since $\Div\X_h\subseteq M_h$, the second equation gives $p_h^n=p_h^{n-1}-(\tau/\eps)\Div\uvec_h^n$ in $L^2$. Substitution gives the sequential update
\begin{subequations}\label{eq:fom-decouple}
\begin{align}
&(\dt\uvec_h^n,\vvec_h)+\nu(\nabla\uvec_h^n,\nabla\vvec_h)+c(\uvec_h^{n-1},\uvec_h^n,\vvec_h)\notag\\
&\qquad\qquad+(\mu+\tau/\eps)(\Div\uvec_h^n,\Div\vvec_h)=(\fvec^n,\vvec_h)+(p_h^{n-1},\Div\vvec_h),\\
&(p_h^n, q_h)=(p_h^{n-1}, q_h)-(\tau/\eps)(\Div\uvec_h^n, q_h). \label{fom:pres}
\end{align}
\end{subequations}
The two divergence coefficients have different roles. At fixed $\tau$, elimination supplies a penalty $\tau/\eps$ even when $\mu=0$. If $\tau/\eps$ already dominates $\mu$, increasing $\mu$ changes this coefficient by a small fraction. In the mixed energy identity, the AC contribution appears in the pressure energy and pressure increment. The separate $\mu$ term provides the divergence dissipation used to estimate convection uniformly in $\nu$.

\begin{proposition}[Energy identity]\label{prop:energy}
With $E_h^n=\norm{\uvec_h^n}^2+\eps\norm{p_h^n}^2$, the scheme satisfies
\begin{align*}
&E_h^n-E_h^{n-1}+\norm{\uvec_h^n-\uvec_h^{n-1}}^2+\eps\norm{p_h^n-p_h^{n-1}}^2\notag\\
&\qquad+2\tau\nu\norm{\nabla\uvec_h^n}^2+2\tau\mu\norm{\Div\uvec_h^n}^2
=2\tau(\fvec^n,\uvec_h^n).
\end{align*}
Each linear time step is uniquely solvable.
\end{proposition}
\begin{proof}
Test the two equations by $\uvec_h^n$ and $p_h^n$, add them, and use $2(a-b,a)=\norm a^2-\norm b^2+\norm{a-b}^2$. The pressure terms cancel and skew convection vanishes. The symmetric part of the eliminated velocity operator contains $\tau^{-1}\norm{\vvec_h}^2+\nu\norm{\nabla\vvec_h}^2+(\mu+\tau/\eps)\norm{\Div\vvec_h}^2$, proving invertibility. Pressure is then updated explicitly.
\end{proof}

\subsection{Divergence-compatible reduced spaces}\label{sect:pod}
Summing the AC update gives $p_h^n=p_h^0-(\tau/\eps)\sum_{j=1}^n\Div\uvec_h^j$.
We therefore take $Q_R=\Div\X_R$ as the reduced pressure increment space,
with $m_R=\dim Q_R\le R$ and $L^2$ projector $P_Q$. For the prescribed
pressure at the start of the reduced trajectory set
\[
 p_R^0=P_Qp_{\rm init},\qquad p_\perp^0=(I-P_Q)p_{\rm init},\qquad
 \widetilde p_R^n=p_\perp^0+p_R^n\in\mathcal Q_R=p_{\rm init}+Q_R.
\]
Each increment lies in $Q_R$, so the component $p_\perp^0$ is constant.
Its pairing with $\Div \vvec_R$ vanishes for every $\vvec_R\in\X_R$. We store
this component once and include it in every reported pressure error.

\subsection{Reduced time stepping}
Restricting~\eqref{eq:fom} to $\X_R\times Q_R$ gives
\begin{subequations}\label{acm:pod:scheme}
\begin{align}
&(\dt\uvec_R^n,\vvec_R)+\nu(\nabla\uvec_R^n,\nabla\vvec_R)+c(\uvec_R^{n-1},\uvec_R^n,\vvec_R)\notag\\
&\qquad+\mu(\Div\uvec_R^n,\Div\vvec_R)-(p_R^n,\Div\vvec_R)=(\fvec^n,\vvec_R),\\
&\eps(\dt p_R^n,q_R)+(\Div\uvec_R^n,q_R)=0.
\end{align}
\end{subequations}
Testing the second equation with the divergence of a reduced velocity test function gives the equivalent update
\begin{subequations}\label{acm:pod:scheme:decouple}
\begin{align}
&(\dt\uvec_R^n,\vvec_R)+\nu(\nabla\uvec_R^n,\nabla\vvec_R)+c(\uvec_R^{n-1},\uvec_R^n,\vvec_R)\notag\\
&\qquad\qquad+(\mu+\tau/\eps)(\Div\uvec_R^n,\Div\vvec_R)=(\fvec^n,\vvec_R)+(p_R^{n-1},\Div\vvec_R),\\
&p_R^n=p_R^{n-1}-(\tau/\eps)\Div\uvec_R^n.
\end{align}
\end{subequations}
Adding the stored initial complement recovers the pressure used when comparing with the full-order solution,
\begin{equation}\label{eq:affine-update}
\widetilde p_R^n=\widetilde p_R^{n-1}-(\tau/\eps)\Div\uvec_R^n
=p_{\mathrm{init}}-(\tau/\eps)\sum_{j=1}^n\Div\uvec_R^j\in\mathcal Q_R.
\end{equation}
Proposition~\ref{prop:energy} applies without a reduced inf-sup condition, since the same pressure--divergence cancellation holds and $\|\widetilde p_R^n\|^2=\|p_R^n\|^2+\|p_\perp^0\|^2$.

Algorithm~\ref{alg:acmpod} uses the finite-element divergence map $D$ and the pressure mass matrix $M_p$.
\begin{algorithm}[htbp]
\caption{Velocity POD and affine pressure evolution}\label{alg:acmpod}
\begin{enumerate}
\item Generate snapshots by~\eqref{eq:fom-decouple}. Let $\Phi$ contain the $R$ retained mass-orthonormal velocity modes. Factor $D\Phi$ in the $M_p$ inner product to obtain a basis $\Psi$ of its range.
\item Assemble $G_R=(D\Phi)^TM_pD\Phi$, $P=\Psi^TM_p\Psi$, $B=\Psi^TM_pD\Phi$, and the reduced viscosity, convection and forcing operators. Retaining the divergence range gives $G_R=B^TP^{-1}B$ when $m_R>0$.
\item Start with $\uvec_R^0=P_R\uvec_{\rm init}$ and $\widetilde p_R^0=p_{\rm init}$. At each step solve~\eqref{acm:pod:scheme:decouple} for the velocity coefficients $\bm{a}^n$ and update $\bm{b}^n=\bm{b}^{n-1}-(\tau/\eps)P^{-1}B\bm{a}^n$. If $m_R=0$, pressure stays at its initial value.
\end{enumerate}
\end{algorithm}

\begin{remark}[Fixed boundary lifting]\label{rem:fixed-lifting}
For steady nonhomogeneous velocity data, the first training snapshot supplies a fixed lifting $\uvec_\ell$. The velocity basis is computed from $\uvec_h^{n_j}-\uvec_\ell$~\cite{busto-lifting}. We include $\Div\uvec_\ell$ with the mode divergences in $Q_R^\ell$, so~\eqref{eq:affine-update} holds for the lifted velocity and retains the complete pressure at the start of training.
\end{remark}

\subsection{Elimination for an independent pressure basis}\label{sect:schur}
Let $Q_M$ be an independently trained pressure space and $P_M$ its $L^2$ projector. The pressure equation of the AC-ROM in~\cite{decaria} implies
\[
p_M^n=p_M^{n-1}-(\tau/\eps)P_M\Div\uvec_R^n.
\]
Taking the admissible pressure test function $P_M\Div\vvec_R$ shows that elimination generates
$(\tau/\eps)(P_M\Div\uvec_R^n,P_M\Div\vvec_R)$.
No divergence containment assumption is needed for this algebraic elimination. For the same velocity space, the difference from the complete grad-div form is exactly
\begin{equation}\label{eq:missing-divergence}
(\Div \uvec_R,\Div \vvec_R)-(P_M\Div \uvec_R,P_M\Div \vvec_R)
=((I-P_M)\Div \uvec_R,(I-P_M)\Div \vvec_R).
\end{equation}
The difference is positive semidefinite and vanishes for every reduced
velocity precisely when $\Div\X_R\subseteq Q_M$. The trajectory error also depends on the
pressure approximation and the nonlinear evolution.


\section{Error estimates}\label{sect:analysis}
We use homogeneous velocity boundary conditions, fixed reduced spaces,
$0<\nu,\eps\le1$, and $0<\mu_0\le\mu\le\mu_1$. Constants may depend
on $T$, the domain and mesh regularity, the full-order inf-sup constant,
$\mu_0^{-1},\mu_1$, and the stated solution bounds. Both estimates
measure the pressure error with weight $\sqrt{\eps}$. We write
$\|\cdot\|_\infty$ for the spatial $L^\infty$ norm.

\subsection{Full-order approximation}\label{sect:rey-robust}
At $t_n=n\tau$, split the exact errors into Stokes projection and
discrete evolution errors,
\begin{equation}\label{eq:fom-error-components}
\begin{aligned}
 \bm{\eta}_u^n&=\uvec^n-\Pst\uvec^n, & \bm{e}_u^n&=\Pst\uvec^n-\uvec_h^n,\quad
 \eta_p^n&=p^n-\Qst p^n, & e_p^n&=\Qst p^n-p_h^n.
\end{aligned}
\end{equation}

\begin{theorem}[Full-order energy error]\label{thm:fom}
Under Assumption~\ref{ass:reg}, initialize $\uvec_h^0=\Pst\uvec^0$ and
$p_h^0=\Qst p^0$. Suppose $\eps h^{-d/2}\le1$ and $\tau C_*\le1/2$.
Then
\begin{equation}\label{eq:fom-bound}
\begin{aligned}
 &\|\uvec^N-\uvec_h^N\|^2+\eps\|p^N-p_h^N\|^2\\
 &\quad+\tau\sum_{n=1}^N\bigl(\nu\|\nabla(\uvec^n-\uvec_h^n)\|^2
          +\mu\|\Div(\uvec^n-\uvec_h^n)\|^2\bigr)
 \le C(h^4+\tau^2+\eps^2).
\end{aligned}
\end{equation}
For common regularity bounds, $C_*$ and $C$ are uniform in $\nu,\eps$.
\end{theorem}
\begin{proof}
For a velocity test function $\bm{z}_h$, write the convective defect as
\[
 \mathcal C^n(\bm{z}_h)=c(\uvec^n,\uvec^n,\bm{z}_h)
                  -c(\uvec_h^{n-1},\uvec_h^n,\bm{z}_h).
\]
Write $\bm{R}_u^n=\uvec_t(t_n)-\dt\Pst\uvec^n$ and
$R_p^n=p_t(t_n)-\dt\Qst p^n$. On a fixed mesh, time differentiation
commutes with the Stokes projection of the velocity--pressure pair.
The backward Euler consistency and the bounds on the projected first
derivatives in Assumption~\ref{ass:reg} give
\begin{equation}\label{eq:res-est}
 \|\bm{R}_u^n\|+\|R_p^n\|\le C(h^2+\tau).
\end{equation}
Subtracting the full-order
scheme from the exact momentum equation and the incompressibility
constraint at $t_n$ leaves, for $(\bm{z}_h,q_h)\in\X_h\times M_h$,
\begin{equation}\label{eq:fom-error-momentum}
\begin{aligned}
 (\dt \bm{e}_u^n,\bm{z}_h)+\nu(\nabla \bm{e}_u^n,\nabla \bm{z}_h)
    +\mu(\Div \bm{e}_u^n,\Div \bm{z}_h)&-(e_p^n,\Div \bm{z}_h)\\
     &=-\mathcal C^n(\bm{z}_h)-(\bm{R}_u^n,\bm{z}_h),\\
 \eps(\dt e_p^n,q_h)+(\Div \bm{e}_u^n,q_h)
     &=\eps(p_t(t_n)-R_p^n,q_h).
\end{aligned}
\end{equation}
Set $\E^n=\|\bm{e}_u^n\|^2+\eps\|e_p^n\|^2$. Testing by $(\bm{e}_u^n,e_p^n)$
cancels the mixed terms. With
$J^n=\|\bm{e}_u^n-\bm{e}_u^{n-1}\|^2+\eps\|e_p^n-e_p^{n-1}\|^2$, this gives
\begin{equation}\label{eq:fom-error-energy}
\begin{aligned}
 \frac{\E^n-\E^{n-1}+J^n}{2\tau}
     +\nu\|\nabla \bm{e}_u^n\|^2+\mu\|\Div \bm{e}_u^n\|^2
   ={}&-(\bm{R}_u^n,\bm{e}_u^n)-\mathcal C^n(\bm{e}_u^n)\\
      &-\eps(R_p^n,e_p^n)+\eps(p_t(t_n),e_p^n).
\end{aligned}
\end{equation}

By~\eqref{eq:fom-error-components} and skew symmetry,
\[
\begin{aligned}
 \mathcal C^n(\bm{e}_u^n)
   &=c(\uvec^n-\Pst\uvec^{n-1},\uvec^n,\bm{e}_u^n)
+c(\Pst\uvec^{n-1},\bm{\eta}_u^n,\bm{e}_u^n)
     +c(\bm{e}_u^{n-1},\Pst\uvec^n,\bm{e}_u^n).
\end{aligned}
\]
The first two advecting fields are divergence free. By H\"older's inequality,
the Stokes projection bounds and Young's inequality applied to the last term,
\[
\begin{gathered}
\begin{aligned}
 &\big|c(\uvec^n-\Pst\uvec^{n-1},\uvec^n,\bm{e}_u^n)
        +c(\Pst\uvec^{n-1},\bm{\eta}_u^n,\bm{e}_u^n)\big|\\
 &\qquad\le\big(\|\uvec^n-\Pst\uvec^{n-1}\|\,\|\nabla\uvec^n\|_\infty
       +\|\Pst\uvec^{n-1}\|_\infty\|\nabla\bm{\eta}_u^n\|\big)\|\bm{e}_u^n\| \le C(\tau+h^2)\|\bm{e}_u^n\|,
\end{aligned}
\\[4pt]
\begin{aligned}
 |c(\bm{e}_u^{n-1},\Pst\uvec^n,\bm{e}_u^n)|
 &\le \|\nabla\Pst\uvec^n\|_\infty\|\bm{e}_u^{n-1}\|\|\bm{e}_u^n\|
       +\tfrac12\|\Pst\uvec^n\|_\infty\|\Div \bm{e}_u^{n-1}\|\|\bm{e}_u^n\|\\
 &\le \tfrac\mu8\|\Div \bm{e}_u^{n-1}\|^2
           +C(1+\mu^{-1})(\|\bm{e}_u^{n-1}\|^2+\|\bm{e}_u^n\|^2).
\end{aligned}
\end{gathered}
\]
Combining these bounds with~\eqref{eq:res-est} and using $\eps\le1$ gives
\[
\begin{aligned}
 &|(\bm{R}_u^n,\bm{e}_u^n)|+|\mathcal C^n(\bm{e}_u^n)|+\eps|(R_p^n,e_p^n)|\\
 &\quad\le\tfrac{\mu}{8}\|\Div \bm{e}_u^{n-1}\|^2
       +C(1+\mu_0^{-1})(\E^{n-1}+\E^n+h^4+\tau^2).
\end{aligned}
\]
Under the common bounds in Assumption~\ref{ass:reg}, $C$ is independent of $\nu,\eps,\mu$.

It remains to estimate $\eps(p_t(t_n),e_p^n)$. Young's inequality
with the pressure energy alone would give $C\eps\|p_t(t_n)\|^2$ on
the right of the squared estimate. To obtain the $O(\eps^2)$ term,
let $\wvec_h^n=L_hI_hp_t(t_n)$ and write
\begin{equation}\label{eq:fom-pressure-defect}
 \eps(p_t(t_n),e_p^n)=\eps(p_t(t_n)-I_hp_t(t_n),e_p^n)
                          +\eps(\Div\wvec_h^n,e_p^n).
\end{equation}
The first term is bounded by
$\eps\|e_p^n\|^2/4+C\eps h^4$. The fixed linear interpolation and
lifting operators,~\eqref{eq:lift}, and $\eps h^{-d/2}\le1$ give
\begin{equation}\label{eq:fom-lift-bounds}
 \|\wvec_h^n\|_{H^1}+\eps\|\wvec_h^n\|_{W^{1,\infty}}\le C,
 \qquad \|\dt\wvec_h^{n+1}\|_{H^1}\le C\quad(n<N).
\end{equation}
Test the first line of~\eqref{eq:fom-error-momentum} with
$\eps\wvec_h^n$. This expresses the second term in~\eqref{eq:fom-pressure-defect}
entirely in terms of velocity errors and known data:
\[
\begin{aligned}
 \eps(\Div\wvec_h^n,e_p^n)
  ={}&\eps(\dt \bm{e}_u^n,\wvec_h^n)
    +\eps\nu(\nabla \bm{e}_u^n,\nabla\wvec_h^n)
    +\eps\mu(\Div \bm{e}_u^n,\Div\wvec_h^n)\\
    &+\eps(\bm{R}_u^n,\wvec_h^n)+\eps\mathcal C^n(\wvec_h^n).
\end{aligned}
\]
Skew symmetry
places the derivative on the lifting, so that~\eqref{eq:fom-lift-bounds}
gives
\begin{equation}\label{eq:fom-lift-quadratic}
\begin{aligned}
 \eps|c(\bm{e}_u^{n-1},\bm{e}_u^n,\wvec_h^n)|
 &\le\eps\|\nabla\wvec_h^n\|_\infty\|\bm{e}_u^{n-1}\|\|\bm{e}_u^n\|
    +\tfrac{\eps}{2}\|\wvec_h^n\|_\infty\|\Div \bm{e}_u^{n-1}\|\|\bm{e}_u^n\|\\
 &\le\tfrac\mu{16}\|\Div \bm{e}_u^{n-1}\|^2+C(\E^{n-1}+\E^n).
\end{aligned}
\end{equation}
For the linear lifting terms, Young's inequality absorbs
$\nu\|\nabla \bm{e}_u^n\|^2/8+\mu\|\Div \bm{e}_u^n\|^2/8$ and leaves
$C(h^4+\tau^2+\eps^2)$. In $\eps\mathcal C^n(\wvec_h^n)$, the
projection and time defects contribute $C\eps(h^2+\tau)$.
For terms linear in the velocity error, skew symmetry moves any
derivative of $\bm{e}_u^n$ to the lifting, giving another
$\mu\|\Div \bm{e}_u^{n-1}\|^2/16+C(\E^{n-1}+\E^n+\eps^2)$.
Since $\bm{e}_u^0=0$, summation by parts in the time term yields
\[
\begin{aligned}
\textstyle  \eps\tau\sum\limits_{n=1}^m(\dt \bm{e}_u^n,\wvec_h^n)
 \textstyle  =\eps(\bm{e}_u^m,\wvec_h^m)
    -\eps\tau\sum\limits_{n=1}^{m-1}(\bm{e}_u^n,\dt\wvec_h^{n+1}) \le\tfrac18\E^m+C\tau\sum\limits_{n=1}^{m-1}\E^n+C\eps^2 .
\end{aligned}
\]
Absorbing the endpoint and lagged divergence terms leaves
\[
\begin{aligned}
 \E^m+\tau\sum_{n=1}^m
   (\nu\|\nabla \bm{e}_u^n\|^2+\mu\|\Div \bm{e}_u^n\|^2)
 \le C\tau\sum_{n=1}^m(\E^{n-1}+\E^n)+C(h^4+\tau^2+\eps^2).
\end{aligned}
\]
The constants are uniform in $\nu,\eps$. Discrete Gr\"onwall under the
stated time step restriction and the Stokes projection bounds
prove~\eqref{eq:fom-bound}.
\end{proof}

\subsection{Reduced projection and evolution errors}
Compare the two schemes on the same time grid with common forcing and
parameters, numbering the comparison levels from zero. Set
$\bm{U}^n=P_R\uvec_h^n$, $\bm{\eta}_{u,R}^n=\uvec_h^n-\bm{U}^n$,
$\bm{\xi}^n=\bm{U}^n-\uvec_R^n$, $\eta_{p,R}^n=(I-P_Q)p_h^n$, and
$\xi_p^n=P_Qp_h^n-p_R^n$.

\begin{assumption}[Discrete velocity bounds]\label{ass:rom-reg}
On the comparison interval,
$\max_n\|\uvec_h^n\|_{L^\infty}\le M_u$ and
$\max_n\|\bm{U}^n\|_{L^\infty}\le M_P$. Write
$g_h^n=\|\nabla\uvec_h^n\|_{L^\infty}$ and
$g_R^n=\|\nabla \bm{U}^n\|_{L^\infty}$. With $C_*$ sufficiently large
depending only on the domain and dimension, assume
\begin{equation}\label{eq:rom-integrated-coefficient}
\begin{aligned}
 a_n&=C_*\bigl[1+\mu_1+(M_u^2+M_P^2)(1+\mu_0^{-1})
            +g_h^{n-1}+g_h^n+g_R^{n-1}+g_R^n\bigr],\\
 \Gamma_R&=\tau\sum_{n=1}^N a_n\le\Gamma_* .
\end{aligned}
\end{equation}
The bounds $M_u,M_P,\Gamma_*$ are independent of $h,\tau,\eps,\nu,N,R$
in the family considered.
\end{assumption}

The separate local condition for the reduced estimate is
\begin{equation}\label{eq:rom-local-step}
 4\tau a_n\le1\qquad(1\le n\le N).
\end{equation}
With $H_n=\|\bm{\eta}_{u,R}^n\|_{H^1}^2+\|\bm{\eta}_{u,R}^{n-1}\|_{H^1}^2$,
define $\T_H=\tau\sum_{n=1}^N H_n$ and the two tails
\[
 \T_{H,a}=\tau\sum_{n=1}^N a_n H_n,\qquad
 \T_D=\tau\sum_{n=1}^N\|\Div\bm{\eta}_{u,R}^n\|^2 .
\]

\begin{theorem}[Reduced energy error]\label{thm:rom}
Under Assumption~\ref{ass:rom-reg} and~\eqref{eq:rom-local-step},
let $\E_R^n=\|\bm{\xi}^n\|^2+\eps\|\xi_p^n\|^2$. Then
\begin{equation}\label{eq:rom-bound}
\begin{aligned}
 &\E_R^N+c\tau\sum_{n=1}^N
      (\nu\|\nabla\bm{\xi}^n\|^2+\mu\|\Div\bm{\xi}^n\|^2)\\
 &\qquad\qquad\qquad\le Ce^{8\Gamma_R}\bigl[\E_R^0+\mu\tau\|\Div\bm{\xi}^0\|^2
                    +\T_{H,a}+\eps^{-1}\T_D\bigr].
\end{aligned}
\end{equation}
\end{theorem}
\begin{proof}
Test the full-order equations~\eqref{eq:fom} with
$(\bm{z}_R,q_R)\in\X_R\times Q_R$ and subtract~\eqref{acm:pod:scheme}.
The fixed $L^2$ projectors give
$(\dt\bm{\eta}_{u,R}^n,\bm{z}_R)=(\dt\eta_{p,R}^n,q_R)=0$.
Since $\Div \bm{z}_R\in Q_R$, both $\eta_{p,R}^n$ and the constant
initial-pressure complement $p_\perp^0$ are orthogonal to $\Div \bm{z}_R$.
Define
\[
 \mathcal N^n(\bm{z}_R)=c(\uvec_h^{n-1},\uvec_h^n,\bm{z}_R)
                     -c(\uvec_R^{n-1},\uvec_R^n,\bm{z}_R).
\]
The evolution errors then solve
\begin{equation}\label{eq:rom-error-system}
\begin{aligned}
 &\textstyle (\dt\bm{\xi}^n,\bm{z}_R)+\nu(\nabla\bm{\xi}^n,\nabla \bm{z}_R)
    +\mu(\Div\bm{\xi}^n,\Div \bm{z}_R)-(\xi_p^n,\Div \bm{z}_R)\\
 &\qquad\qquad\textstyle =-\nu(\nabla\bm{\eta}_{u,R}^n,\nabla \bm{z}_R)
    -\mu(\Div\bm{\eta}_{u,R}^n,\Div \bm{z}_R)-\mathcal N^n(\bm{z}_R),\\
 &\textstyle  \eps(\dt\xi_p^n,q_R)+(\Div\bm{\xi}^n,q_R)=-(\Div\bm{\eta}_{u,R}^n,q_R).
\end{aligned}
\end{equation}
Testing with $(\bm{\xi}^n,\xi_p^n)$ cancels the two evolution
pressure terms. In the continuity residual, Young's inequality gives
\[
 |(\Div\bm{\eta}_{u,R}^n,\xi_p^n)|
 \le \tfrac1{2\eps}\|\Div\bm{\eta}_{u,R}^n\|^2
                  +\tfrac{\eps}{2}\|\xi_p^n\|^2 .
\]
The second term belongs to $\E_R^n$, whereas the first produces
$\eps^{-1}\T_D$ after summation.

For the convection term, add and subtract the contributions from
$(\bm{U}^{n-1},\uvec_h^n)$ and $(\bm{U}^{n-1},\bm{U}^n)$. Skew symmetry eliminates
$c(\uvec_R^{n-1},\bm{\xi}^n,\bm{\xi}^n)$, leaving the exact decomposition
\[
 \mathcal N^n(\bm{\xi}^n)
 =c(\bm{\eta}_{u,R}^{n-1},\uvec_h^n,\bm{\xi}^n)
  +c(\bm{U}^{n-1},\bm{\eta}_{u,R}^n,\bm{\xi}^n)
  +c(\bm{\xi}^{n-1},\bm{U}^n,\bm{\xi}^n).
\]
By~\eqref{eq:skew}, $2ab\le a^2+b^2$ and the definition of $a_n$
in~\eqref{eq:rom-integrated-coefficient}, it yields
\[
\begin{aligned}
 &|c(\bm{\eta}_{u,R}^{n-1},\uvec_h^n,\bm{\xi}^n)|
  +|c(\bm{U}^{n-1},\bm{\eta}_{u,R}^n,\bm{\xi}^n)|\\
 &\quad\le C\big[(g_h^n+M_u)\|\bm{\eta}_{u,R}^{n-1}\|_{H^1}
       +(M_P+g_R^{n-1})\|\bm{\eta}_{u,R}^{n}\|_{H^1}\big]\|\bm{\xi}^n\| \le a_n(H_n+\E_R^n).
\end{aligned}
\]
For the third convection term,
\[
\begin{aligned}
 |c(\bm{\xi}^{n-1},\bm{U}^n,\bm{\xi}^n)|
 &\le g_R^n\|\bm{\xi}^{n-1}\|\|\bm{\xi}^n\|
         +\tfrac{M_P}{2}\|\Div\bm{\xi}^{n-1}\|\|\bm{\xi}^n\|\\
 &\le\tfrac\mu4\|\Div\bm{\xi}^{n-1}\|^2+
 C(g_R^n+M_P^2/\mu_0)(\|\bm{\xi}^{n-1}\|^2+\|\bm{\xi}^n\|^2).
\end{aligned}
\]
For the two linear projection terms, Cauchy--Schwarz and Young's inequality
$ab\le a^2+b^2/4$ give
\[
\begin{aligned}
 &\nu|(\nabla\bm{\eta}_{u,R}^n,\nabla\bm{\xi}^n)|+\mu|(\Div\bm{\eta}_{u,R}^n,\Div\bm{\xi}^n)|\\
 &\quad\le \tfrac{\nu}{4}\|\nabla\bm{\xi}^n\|^2+\tfrac{\mu}{4}\|\Div\bm{\xi}^n\|^2
       +\nu\|\nabla\bm{\eta}_{u,R}^n\|^2+\mu\|\Div\bm{\eta}_{u,R}^n\|^2\\
 &\quad\le \tfrac{\nu}{4}\|\nabla\bm{\xi}^n\|^2+\tfrac{\mu}{4}\|\Div\bm{\xi}^n\|^2
       +C(\nu+\mu)H_n,
\end{aligned}
\]
where $\|\Div\bm{\eta}_{u,R}^n\|^2\le d\|\nabla\bm{\eta}_{u,R}^n\|^2\le dH_n$.
Collecting the estimates and dropping nonnegative squared time increments gives
\begin{equation}\label{eq:rom-one-step-bound}
\begin{aligned}
 \frac{\E_R^n-\E_R^{n-1}}{2\tau}
    +\frac{3\nu}{4}\|\nabla\bm{\xi}^n\|^2+\frac{3\mu}{4}\|\Div\bm{\xi}^n\|^2
 &\le\frac\mu4\|\Div\bm{\xi}^{n-1}\|^2+a_n(\E_R^n+\E_R^{n-1})\\
 &\quad+a_nH_n+\frac1{2\eps}\|\Div\bm{\eta}_{u,R}^n\|^2.
\end{aligned}
\end{equation}
Introduce $F_n=\E_R^n+(\mu\tau/2)\|\Div\bm{\xi}^n\|^2$ and $x_n=2\tau a_n$.
Multiplying~\eqref{eq:rom-one-step-bound} by $2\tau$ yields
\begin{equation}\label{eq:rom-summed-bound}
 (1-x_n)F_n+d_n\le(1+x_n)F_{n-1}+r_n,
\end{equation}
where
\[
 \begin{aligned}
 d_n=(3\nu\tau/2)\|\nabla\bm{\xi}^n\|^2+\mu\tau\|\Div\bm{\xi}^n\|^2,\quad
 r_n=2\tau a_n H_n+(\tau/\eps)\|\Div\bm{\eta}_{u,R}^n\|^2 .
 \end{aligned}
\]
To retain the dissipation when $a_n$ varies with time, set
$G_0=1$ and $G_m=\prod_{n=1}^m(1+x_n)/(1-x_n)$.
Since $0\le x_n\le1/2$, $G_m\le\exp(8\tau\sum_{n=1}^ma_n)$.
Divide~\eqref{eq:rom-summed-bound} by $(1-x_n)G_n$ and sum.
The energies telescope, and $(1-x_n)G_n\le G_m$ gives
\[
 F_m+\sum_{n=1}^m d_n\le G_m\Bigl(F_0+2\sum_{n=1}^m r_n\Bigr).
\]
At $m=N$ this is~\eqref{eq:rom-bound}. In particular, the
Gr\"onwall factor depends on the time integral of $a_n$.
\end{proof}

\paragraph{\textbf{Verification of the discrete velocity bounds}}
The coefficient $a_n$ comes from the convection estimate. A velocity
projection that is accurate only in $L^2$ need not control its gradient.
The following mesh and POD-tail conditions imply pointwise control of
the coefficients $a_n$ in Assumption~\ref{ass:rom-reg} via the inverse
estimates of Novo and Rubino~\cite[Sections~3.1 and~5]{novo}.

\begin{proposition}[Sufficient resolution conditions in dimension $d$]
\label{prop:mesh-ratio-closure}
Let $d\in\{2,3\}$, $0<h\le1$, and retain the hypotheses of
Theorem~\ref{thm:fom}, including the Stokes projection bound.
Suppose that
\begin{equation*}
 \max_{0\le n\le N}\|\bm{e}_u^n\|
       \le C_E(h^s+\tau+\eps),\qquad s\ge\frac{d+2}{2},
\end{equation*}
with parameter-independent positive constant $C_E$.
Let $\{\uvec_h^n\}_{n=0}^N$ be the complete, equally weighted,
uncentered ensemble used to construct the exact POD, and set
$\Lambda_{R,1}=\sum_{i>R}\lambda_i\|\nabla\bm{\phi}_i\|^2$.
Assume
\begin{equation*}
 \tau+\eps\le c_{\rm mesh}h^{(d+2)/2},\qquad
 (N+1)\Lambda_{R,1}\le c_{\rm tail}h^d,
\end{equation*}
with fixed $c_{\rm mesh},c_{\rm tail}$. Then
\begin{equation*}
 \max_{0\le n\le N}
 \bigl(\|\uvec_h^n\|_{W^{1,\infty}}
                   +\|\bm{U}^n\|_{W^{1,\infty}}\bigr)\le L_*,
 \qquad \max_n a_n\le a_*.
\end{equation*}
Here $L_*,a_*$ are independent of $h,\tau,\eps,\nu,N,R$.
Consequently Assumption~\ref{ass:rom-reg} holds with
$\Gamma_*=Ta_*$, and $\T_{H,a}\le a_*\T_H$.
The separate condition $4\tau a_*\le1$ suffices for
\eqref{eq:rom-local-step}.
\end{proposition}
\begin{proof}
First, $\uvec_h^n=\Pst\uvec^n-\bm{e}_u^n$, the assumed projection bound,
and the finite-element inverse inequality give
\begin{align*}
 \textstyle  \max\limits_n\|\uvec_h^n\|_{W^{1,\infty}}
 &\le C_A+Ch^{-1-d/2}\max_n\|\bm{e}_u^n\| \le C_A+CC_E\bigl(h^{s-(d+2)/2}+c_{\rm mesh}\bigr)\le C.
\end{align*}
Second, the inverse inequality,
Poincar\'e's inequality, and the full-ensemble POD identity imply
\begin{align*}
 \max_n\|\bm{\eta}_{u,R}^n\|_{W^{1,\infty}}
 &\le Ch^{-\frac{d}{2}}\max_n\|\nabla\bm{\eta}_{u,R}^n\|
 \le Ch^{-\frac{d}{2}}
  \left(\sum_{n=0}^N\|\nabla\bm{\eta}_{u,R}^n\|^2\right)^{1/2}\\
 &=Ch^{-\frac{d}{2}}\sqrt{(N+1)\Lambda_{R,1}}\le C.
\end{align*}
Since $\bm{U}^n=\uvec_h^n-\bm{\eta}_{u,R}^n$, both strong-norm bounds follow.
Choose $M_u,M_P$ accordingly and use the definitions of $a_n$,
$\Gamma_R$ and $\T_{H,a}$ to obtain the remaining conclusions.
\end{proof}

Theorem~\ref{thm:fom} supplies the sufficient spatial order in two
dimensions. In three dimensions $s\ge5/2$ follows from the order-$k$
estimate for the compatible start in Section~\ref{sect:mesh-derivative-closure}
under its hypotheses. Both cases require the stated POD tail bound on
the training ensemble. Independent prediction requires its own velocity bounds.

\subsection{Pressure accumulation and the training divergence tail}\label{sect:rank-tail}
Suppose $\widetilde p_R^0=p_h^0$. Subtracting the two AC updates gives the full pressure error
\begin{equation}\label{eq:total-pressure-accumulation}
 p_h^n-\widetilde p_R^n=-\frac{\tau}{\eps}
           \sum_{j=1}^n\Div(\uvec_h^j-\uvec_R^j).
\end{equation}
This identity concerns the pressure actually evolved by the ROM. The best affine pressure projection also has a time history. In fact, since $\Div P_R\uvec_h^j\in Q_R$, applying $I-P_Q$ to the full-order AC equation gives
\begin{equation}\label{eq:pressure-tail}
 (I-P_Q)(p_h^n-p_h^0)
      =-\frac{\tau}{\eps}\sum_{j=1}^n(I-P_Q)\Div\bm{\eta}_{u,R}^j.
\end{equation}
Thus a divergence error outside $Q_R$ contributes even when the pressure increment is projected optimally at the current time. With $\eta_{p,R,\mathrm{aff}}^n=(I-P_Q)(p_h^n-p_h^0)$, orthogonality and discrete Cauchy--Schwarz give
\begin{equation}\label{eq:affine-pressure-error}
\begin{aligned}
\textstyle  \|p_h^n-\widetilde p_R^n\|^2&\textstyle =\|\xi_p^n\|^2+\|\eta_{p,R,\mathrm{aff}}^n\|^2,\\
\textstyle  \eps\|\eta_{p,R,\mathrm{aff}}^n\|^2
 &\textstyle =\eps^{-1}\Big\|\tau\sum_{j=1}^n(I-P_Q)\Div\bm{\eta}_{u,R}^j\Big\|^2
 \le T\eps^{-1}\T_D .
\end{aligned}
\end{equation}

Take the exact, uncentered, equally weighted $L^2$ POD of all consecutive snapshots $\mathcal U=[\uvec_h^0,\ldots,\uvec_h^N]$. Its singular value decomposition is $\mathcal U=\sum_{i=1}^{r_*}\sigma_i\bm{\phi}_i\vvec_i^T$, where $\sigma_i^2=(N+1)\lambda_i$ and the $\vvec_i$ are orthonormal temporal vectors. Define
\[
 \Pi_R=\sum_{i=1}^R\vvec_i\vvec_i^T,\qquad
 \mathcal Z=[-\eps^{-1}\Div\uvec_h^0,\dt p_h^1,\ldots,\dt p_h^N],
 \qquad \|A\|_F^2=\sum_j\|A\bm{e}_j\|^2 .
\]
\begin{proposition}[AC temporal-tail identity]\label{prop:temporal-tail}
For $0\le R\le r_*$, the complete-column divergence tail satisfies
\begin{equation}\label{eq:temporal-tail}
\textstyle  \frac{\tau}{\eps}\sum_{n=0}^N\|\Div\bm{\eta}_{u,R}^n\|^2
 =\eps\tau\|\mathcal Z(I-\Pi_R)\|_F^2
 =\frac{\tau(N+1)}{\eps}\sum_{i>R}\lambda_i\|\Div\bm{\phi}_i\|^2 .
\end{equation}
It is nonincreasing along nested POD spaces and vanishes at $R=r_*$. If $\Div\uvec_h^0=0$, then
\begin{equation}\label{eq:div-tail-bound}
 \eps^{-1}\T_D\le\frac{\tau(N+1)}{\eps}
          \sum_{i>R}\lambda_i\|\Div\bm{\phi}_i\|^2
 \le\eps B_{p,h},\qquad B_{p,h}=\tau\sum_{n=1}^N\|\dt p_h^n\|^2 .
\end{equation}
\end{proposition}
\begin{proof}
The singular value decomposition gives $P_R\mathcal U=\mathcal U\Pi_R$. Consequently the spatial projection error is the right temporal residual $\mathcal U(I-\Pi_R)$. Taking the divergence columnwise and using the AC update~\eqref{fom:pres} gives
\begin{equation}\label{eq:temporal-tail-operator}
 \Div(I-P_R)\mathcal U=(\Div\mathcal U)(I-\Pi_R)
                     =-\eps\mathcal Z(I-\Pi_R).
\end{equation}
This temporal identity avoids a spatial commutation assumption on $\Div P_R$ and $P_Q\Div$. The zeroth column of $\mathcal Z$ accounts for the initial divergence. Squaring the column norms gives the first equality in~\eqref{eq:temporal-tail}. Expanding the residual in discarded singular vectors gives the second,
\begin{align}\label{eq:div-tail-spectral-identity}
 \textstyle \sum\limits_{n=0}^N\|\Div\bm{\eta}_{u,R}^n\|^2
 &\textstyle =\sum\limits_{i,j>R}\sigma_i\sigma_j(\Div\bm{\phi}_i,\Div\bm{\phi}_j)
               \vvec_i^T\vvec_j \textstyle =(N+1)\sum\limits_{i>R}\lambda_i\|\Div\bm{\phi}_i\|^2 .
\end{align}
Each retained mode therefore subtracts a nonnegative contribution. To bound the tail, omit the zeroth residual column on the left and use the orthogonal decomposition
$\|\mathcal Z\|_F^2=\|\mathcal Z\Pi_R\|_F^2+\|\mathcal Z(I-\Pi_R)\|_F^2$ on the right. With a divergence-free start this gives~\eqref{eq:div-tail-bound}.
\end{proof}
When $\Div\uvec_h^0=0$, the retained and discarded parts of the initial snapshot satisfy
$\Div P_R\uvec_h^0=-\Div(I-P_R)\uvec_h^0$. Their divergences cancel in the full snapshot but may each be nonzero.
Summing from $n=1$ omits the nonnegative term $(\tau/\eps)\|\Div(I-P_R)\uvec_h^0\|^2$ from~\eqref{eq:temporal-tail}.
Hence the first inequality in~\eqref{eq:div-tail-bound} is an equality exactly when $\Div P_R\uvec_h^0=0$.
This holds, for example, for a start from rest or whenever $\uvec_h^0\in\X_R$.
The monotonicity in $R$ applies to the sum including $n=0$.
A restart with $\Div\uvec_h^0\ne0$ adds $(\tau/\eps)\|\Div\uvec_h^0\|^2$ to the last bound. An independent prediction interval, subsampling, or a change of snapshot weights requires a separate projection estimate.

\subsection{Compatible initialization and the unweighted pressure-derivative bound}\label{sect:mesh-derivative-closure}
Proposition~\ref{prop:temporal-tail} reduces the inverse-$\eps$ term to $\eps B_{p,h}$. The AC update alone gives no uniform bound on $B_{p,h}$. We choose an initial pressure that controls the first acceleration, propagate that control by a second time difference, and recover $\dt p_h^n$ from the once-differenced momentum equation by full-order inf-sup stability.

Start with $\uvec_h^0=\Pst\uvec^0$ and choose $(\vvec_h^0,p_h^0)\in V_h\times M_h$ from the initial momentum balance
\begin{equation}\label{eq:compat-initial-momentum}
 (\vvec_h^0,\bm{z}_h)+\nu(\nabla\uvec_h^0,\nabla \bm{z}_h)
  +c(\uvec_h^0,\uvec_h^0,\bm{z}_h)-(p_h^0,\Div \bm{z}_h)=(\fvec^0,\bm{z}_h)
       \quad(\bm{z}_h\in\X_h).
\end{equation}
The mass form on $V_h$ and Scott--Vogelius inf-sup stability give a unique pair. The constraint $\vvec_h^0\in V_h$ supplies a divergence-free initial velocity derivative. For $n\ge1$ set $\vvec_h^n=\dt\uvec_h^n$, $q_h^n=\dt p_h^n$, $\wvec_h^n=\dt \vvec_h^n$, and $r_h^n=\dt q_h^n$, with the starting value $q_h^0=-\Div\uvec_h^0/\eps=0$. This discrete convention permits $p_t(0)\ne0$.

\begin{assumption}[Regularity and approximation for derivative closure]
\label{ass:mesh-derivative-data}
Let $(k,k-1)$ be the Scott--Vogelius degrees with $k\ge1+\max\{1,d/2\}$. On the homogeneous-boundary domain suppose
\begin{equation*}
 \begin{aligned}
 &\max_{0\le t\le T}
 \sum_{j=0}^2\bigl(\|\partial_t^j\uvec(t)\|_{H^{k+1}}
                   +\|\partial_t^jp(t)\|_{H^k}\bigr) +\|\uvec_{ttt}\|_{L^2(0,T;L^2)}
 +\|\fvec\|_{H^2(0,T;L^2)}\le C_{\mathrm{reg}}.
 \end{aligned}
\end{equation*}
The derivatives have the stated traces, and $\partial_t^j\uvec$ satisfies
the homogeneous velocity boundary condition for $j=0,1,2$.
On the quasi-uniform fitted meshes, require the approximation bounds
\begin{equation*}
 \max_{0\le t\le T}\sum_{j=0}^2
 \left(\|\partial_t^j\uvec-\Pst\partial_t^j\uvec\|_{H^1}
       +\|\partial_t^jp-\Qst\partial_t^jp\|\right)
 \le C_{\mathrm{app}}h^k.
\end{equation*}
Here each pressure projection is paired with the corresponding velocity
derivative. The constants $C_{\mathrm{reg}}$ and $C_{\mathrm{app}}$ are
independent of $h,\tau,\eps,\nu$. The pressure interpolant into
polynomials of degree $k-1$, with its mean removed, satisfies
\[
 \|q-I_hq\|\le Ch^k\|q\|_{H^k},\qquad q\in H^k(\Omega)\cap M.
\]
\end{assumption}

\begin{proposition}[Compatible initial pressure and the first acceleration]\label{prop:compat-startup}
Under Assumptions~\ref{ass:reg} and~\ref{ass:mesh-derivative-data}, the pair defined by~\eqref{eq:compat-initial-momentum} satisfies
\begin{equation}\label{eq:compat-initial-approximation}
\begin{aligned}
 \|\vvec_h^0-\Pst\uvec_t(0)\|+\|p_h^0-\Qst p^0\| \le Ch^k,\quad
 \|\vvec_h^0\|_{H^1}+\nu\|\mathcal L_h\vvec_h^0\| \le C ,
\end{aligned}
\end{equation}
where $(\mathcal L_h\bm{a}_h,\bm{z}_h)=(\nabla \bm{a}_h,\nabla \bm{z}_h)$ on $\X_h$. For the first time step,
\begin{equation}\label{eq:compat-first-acceleration}
 \|\wvec_h^1\|^2+\eps\|r_h^1\|^2
 +\tau\nu\|\nabla \wvec_h^1\|^2+\tau\mu\|\Div \wvec_h^1\|^2\le C .
\end{equation}
Both constants are uniform in $h,\tau,\nu,\eps$. For the second-order projection bounds of Assumption~\ref{ass:reg}, the same conclusions hold with $h^2$ in~\eqref{eq:compat-initial-approximation}, provided $\uvec_t(0)$ is uniformly bounded in $H^2$ and $\fvec$ in $H^2(0,T;L^2)$.
\end{proposition}
\begin{proof}
Set $\bm{s}_h^0=\Pst\uvec_t(0)$. Stokes orthogonality in~\eqref{eq:compat-initial-momentum}, testing with $\vvec_h^0-\bm{s}_h^0\in V_h$, and inf-sup stability give
\[
\left\{
\begin{aligned}
 &\textstyle \bm{k}_h^0=(\bm{\eta}_u^0\cdot\nabla)\uvec^0+(\uvec_h^0\cdot\nabla)\bm{\eta}_u^0,
       \qquad \|\bm{k}_h^0\|\le C\|\bm{\eta}_u^0\|_{H^1}\le Ch^k,\\
 &\textstyle (p_h^0-\Qst p^0,\Div \bm{z}_h)=(\vvec_h^0-\uvec_t(0)-\bm{k}_h^0,\bm{z}_h),\qquad \bm{z}_h\in\X_h,\\
 &\textstyle \|\vvec_h^0-\bm{s}_h^0\|\le\|\uvec_t(0)-\bm{s}_h^0\|+\|\bm{k}_h^0\|\le Ch^k,\\
 &\textstyle \beta_0\|p_h^0-\Qst p^0\|
 \le\sup_{0\ne \bm{z}_h\in\X_h}\frac{|(\vvec_h^0-\uvec_t(0)-\bm{k}_h^0,\bm{z}_h)|}{\|\nabla \bm{z}_h\|}\le Ch^k .
\end{aligned}
\right.
\]
The inverse inequality and integration by parts give
\[
\begin{aligned}
 \|\nabla(\vvec_h^0-\uvec_t(0))\|&\le Ch^{-1}\|\vvec_h^0-\bm{s}_h^0\|
            +\|\nabla(\bm{s}_h^0-\uvec_t(0))\|\le Ch^{k-1},\\
 \|\mathcal L_h\vvec_h^0\|&\le\|\Delta\uvec_t(0)\|+Ch^{-1}\|\nabla(\vvec_h^0-\uvec_t(0))\|
                  \le C(1+h^{k-2}).
\end{aligned}
\]
Thus~\eqref{eq:compat-initial-approximation} holds for $k\ge2$. Define the mass representatives on $\X_h$ by
\[
\begin{aligned}
 (\mathcal C_h(\bm{a},\bm{b}),\bm{z}_h)&=c(\bm{a},\bm{b},\bm{z}_h),\qquad \bm{H}_h^0=\mathcal C_h(\vvec_h^0,\uvec_h^0),\\
 (\bm{R}_h^0,\bm{z}_h)&=(\fvec_t(0)-\nu\mathcal L_h\vvec_h^0,\bm{z}_h)-c(\uvec_h^0,\vvec_h^0,\bm{z}_h),\\
 \|\bm{R}_h^0\|&\le\|\fvec_t(0)\|+\nu\|\mathcal L_h\vvec_h^0\|
                  +\|\uvec_h^0\|_\infty\|\nabla \vvec_h^0\|\le C,\\
 \|\bm{H}_h^0\|&\le\|\vvec_h^0\|\,\|\nabla\uvec_h^0\|_\infty\le C .
\end{aligned}
\]
Subtracting~\eqref{eq:compat-initial-momentum} from the first momentum step and dividing by $\tau$,
with $\vvec_h^1=\vvec_h^0+\tau \wvec_h^1$ and $q_h^1=\tau r_h^1$, gives
\[
\begin{aligned}
 (\wvec_h^1,\bm{z}_h)&+\tau\nu(\nabla \wvec_h^1,\nabla \bm{z}_h)
 +\tau\mu(\Div \wvec_h^1,\Div \bm{z}_h)+\tau c(\uvec_h^0,\wvec_h^1,\bm{z}_h)\\
 &\qquad-\tau(r_h^1,\Div \bm{z}_h)=(\bm{R}_h^0+\dt\fvec^1-\fvec_t(0),\bm{z}_h),\\
 \eps r_h^1&=-\Div\uvec_h^1/\tau=-\tau\Div \wvec_h^1 .
\end{aligned}
\]
Testing with $(\wvec_h^1,r_h^1)$ and using skew symmetry and Young's inequality gives
\[
\begin{aligned}
 &\|\wvec_h^1\|^2+\eps\|r_h^1\|^2+\tau\nu\|\nabla \wvec_h^1\|^2+\tau\mu\|\Div \wvec_h^1\|^2\\
 &\quad=(\bm{R}_h^0+\dt\fvec^1-\fvec_t(0),\wvec_h^1)
 \le\tfrac12\|\wvec_h^1\|^2+\|\bm{R}_h^0\|^2+\tau\|\fvec_{tt}\|_{L^2(0,\tau;L^2)}^2 .
\end{aligned}
\]
\end{proof}

Proposition~\ref{prop:compat-startup} gives $\bm{e}_u^0=0$ and $\eps\|e_p^0\|^2\le C\eps h^{2k}$. Retaining this initial energy in the proof of Theorem~\ref{thm:fom} and using the order-$k$ projection estimates gives $\max_n\|\bm{e}_u^n\|\le C(h^k+\tau+\eps)$ for the compatible start. We now estimate its first time difference quotient. Write $\bm{U}_h^n=\Pst\uvec^n$, $P_h^n=\Qst p^n$, and $\bm{V}_h^n=\dt \bm{U}_h^n$. With $\vvec_h^n=\dt\uvec_h^n$ and $q_h^n=\dt p_h^n$, put $\bm{a}_h^n=\bm{V}_h^n-\vvec_h^n$ and $b_h^n=\dt P_h^n-q_h^n$ for $n\ge1$.
\begin{proposition}[First time-difference error]\label{prop:mesh-derivative-error}
Under Assumptions~\ref{ass:reg} and~\ref{ass:mesh-derivative-data}, use the initialization~\eqref{eq:compat-initial-momentum} and the full-order restrictions $\eps h^{-d/2}\le1$, $\tau C_*\le1/2$. If
\begin{equation}\label{eq:mesh-base-resolution}
 \mathfrak A_h=h^k+\tau+\eps\le C_bh^{1+d/2}
\end{equation}
for fixed $C_b$, then a sufficiently small time step depending only on the fixed bounds gives
\begin{equation}\label{eq:mesh-derivative-error}
\begin{aligned}
 &\max_{1\le n\le N}\bigl(\|\bm{a}_h^n\|^2+\eps\|b_h^n\|^2\bigr)
 +\tau\sum_{n=2}^N\bigl(\nu\|\nabla \bm{a}_h^n\|^2+\mu\|\Div \bm{a}_h^n\|^2\bigr)
 \le C\delta_h^2,\\
 &\hspace{30mm}\delta_h=h^{k-1}+(\tau+\eps)/h+\sqrt\eps .
\end{aligned}
\end{equation}
The constant is uniform in $h,\tau,\nu,\eps$ within this family.
\end{proposition}
\begin{proof}
Set $\bm{B}_h^n=\mathcal C_h(\bm{U}_h^{n-1},\bm{U}_h^n)-\mathcal C_h(\uvec^n,\uvec^n)$ and
$(\bm{\mathcal R}_h^n,\bm{z}_h)=(\bm{V}_h^n-\uvec_t(t_n)+\bm{B}_h^n,\bm{z}_h)$.
Differencing the error equations with $\Div\bm{U}_h^n=0$ gives, for $n\ge2$,
\begin{equation}\label{eq:mesh-derivative-system}
\begin{aligned}
 (\dt \bm{a}_h^n,\bm{z}_h)&+\nu(\nabla \bm{a}_h^n,\nabla \bm{z}_h)
     +\mu(\Div \bm{a}_h^n,\Div \bm{z}_h)-(b_h^n,\Div \bm{z}_h)\\
 &+c(\uvec_h^{n-1},\bm{a}_h^n,\bm{z}_h)
     +c(\bm{a}_h^{n-1},\uvec_h^{n-1},\bm{z}_h)=(\bm{F}_h^n,\bm{z}_h),\\
 \eps(\dt b_h^n,s_h)&+(\Div \bm{a}_h^n,s_h)=\eps(\dt^2 P_h^n,s_h),\\
 \bm{F}_h^n&=\dt\bm{\mathcal R}_h^n-\mathcal C_h(\bm{e}_u^{n-1},\bm{V}_h^n)
                         -\mathcal C_h(\bm{V}_h^{n-1},\bm{e}_u^{n-1}).
\end{aligned}
\end{equation}
Let $J_h$ denote nodal velocity interpolation. Time averaging, the backward Euler remainder and $\bm{U}_h^{n-1}=\bm{U}_h^n-\tau\bm{V}_h^n$ give
\[
\begin{gathered}
\begin{aligned}
 \|\bm{V}_h^n\|_{W^{1,\infty}}&\le\sup_t\big(\|J_h\uvec_t\|_{W^{1,\infty}}
  +Ch^{-d/2}\|\Pst\uvec_t-J_h\uvec_t\|_{H^1}\big)\le C,\\
 \dt(\bm{V}_h^n-\uvec_t(t_n))&=-\dt^2\bm{\eta}_u^n+\dt(\dt\uvec^n-\uvec_t(t_n)),\\
 \|\dt(\bm{V}_h^n-\uvec_t(t_n))\|&\le Ch^k+C\sqrt\tau\,\|\uvec_{ttt}\|_{L^2(t_{n-2},t_n;L^2)},
\end{aligned}
\\[2pt]
\begin{aligned}
 \bm{B}_h^n={}&-\mathcal C_h(\bm{\eta}_u^n,\uvec^n)-\mathcal C_h(\bm{U}_h^n,\bm{\eta}_u^n)
                 -\tau\mathcal C_h(\bm{V}_h^n,\bm{U}_h^n),\\
 \|\dt\bm{B}_h^n\|\le{}& C\big(\|\bm{\eta}_u^{n-1}\|_{H^1}+\|\bm{\eta}_u^n\|_{H^1}
    +\|\dt\bm{\eta}_u^n\|_{H^1}+\tau(1+\|\dt\bm{V}_h^n\|)\big)\le C(h^k+\tau).
\end{aligned}
\end{gathered}
\]
The last bound uses the product rule and zero divergence of the advecting fields. Time averaging gives $\|\dt\bm{V}_h^n\|+\|\dt^2P_h^n\|\le C$. Each time slab enters at most twice, so summation and inverse estimation using~\eqref{eq:mesh-base-resolution} give
\begin{align}
 \tau\sum_{n=2}^N\|\dt\bm{\mathcal R}_h^n\|^2&\le C(h^{2k}+\tau^2),\notag\\
 \|\bm{F}_h^n-\dt\bm{\mathcal R}_h^n\|&\le C\|\bm{e}_u^{n-1}\|_{H^1}
       \le Ch^{-1}\|\bm{e}_u^{n-1}\|\le Ch^{-1}\mathfrak A_h,\notag\\
 \tau\sum_{n=2}^N\|\bm{F}_h^n\|^2&\le C\big((h^k+\tau)^2+h^{-2}\mathfrak A_h^2\big),
 \label{eq:mesh-derivative-force}\\
 \max_n\|\uvec_h^n\|_{W^{1,\infty}}&\le
 \max_n\|\bm{U}_h^n\|_{W^{1,\infty}}+Ch^{-1-d/2}\mathfrak A_h\le C .
 \label{eq:mesh-base-strong-bound}
\end{align}

Set $A_n=\|\bm{a}_h^n\|^2+\eps\|b_h^n\|^2$. Since $\bm{a}_h^1=\bm{V}_h^1-\vvec_h^0-\tau\wvec_h^1$, $q_h^1=\tau r_h^1$ and $\Div\bm{a}_h^1=-\tau\Div\wvec_h^1$, Proposition~\ref{prop:compat-startup} with $\|\bm{V}_h^1-\Pst\uvec_t(0)\|\le C\tau$ and $\|\dt P_h^1\|\le C$ gives $A_1+\mu\tau\|\Div\bm{a}_h^1\|^2\le C(h^{2k}+\tau^2+\eps)$.
Test~\eqref{eq:mesh-derivative-system} with $(\bm{a}_h^n,b_h^n)$. The pressure coupling and first convection term cancel. Young's inequality,~\eqref{eq:mesh-base-strong-bound} and $\|\dt^2 P_h^n\|\le C$ then give
\[
\begin{aligned}
 A_n-A_{n-1}&+2\tau\nu\|\nabla \bm{a}_h^n\|^2+2\tau\mu\|\Div \bm{a}_h^n\|^2\\
 &\le\tfrac{\mu\tau}{2}\|\Div \bm{a}_h^{n-1}\|^2+C\tau(A_{n-1}+A_n)
                      +\tau\|\bm{F}_h^n\|^2+C\tau\eps .
\end{aligned}
\]
Discrete Gr\"onwall for $A_n+(\mu\tau/2)\|\Div \bm{a}_h^n\|^2$, followed by summation with~\eqref{eq:mesh-derivative-force} and the bound on $A_1+\mu\tau\|\Div\bm a_h^1\|^2$, gives~\eqref{eq:mesh-derivative-error}.
\end{proof}
\begin{theorem}[Uniform unweighted pressure time derivative]\label{thm:pressure-derivative-uniform}
Suppose Assumptions~\ref{ass:reg} and~\ref{ass:mesh-derivative-data} hold on fitted quasi-uniform meshes in $d=2,3$. Let $C_\tau,C_\eps>0$ be fixed and suppose
\begin{equation}\label{eq:mesh-derivative-coupling}
 s=\max\{1,d/2\},\qquad k\ge1+s,\qquad
 \tau\le C_\tau h^{1+s},\qquad \eps\le C_\eps h^{2s}.
\end{equation}
With~\eqref{eq:compat-initial-momentum} and sufficiently small $h$, the full-order solution satisfies
\begin{equation}\label{eq:unweighted-pressure-derivative-assumption}
 B_{p,h}=\tau\sum_{n=1}^N\|\dt p_h^n\|^2\le C_p .
\end{equation}
The constant depends only on the data bounds, $T$, the domain and mesh regularity, the inf-sup and stabilization bounds, and $C_\tau,C_\eps$.
\end{theorem}

\begin{proof}
\emph{Bounds on the discrete velocities.}
The compatible-start full-order estimate above and Proposition~\ref{prop:mesh-derivative-error} give $\max_n\|\bm{e}_u^n\|\le C(h^k+\tau+\eps)$ and $\max_{n\ge1}\|\dt \bm{e}_u^n\|\le C\delta_h$. Under~\eqref{eq:mesh-derivative-coupling} these are $O(h^{1+s})$ and $O(h^s)$, respectively. An inverse inequality costs $h^{-1-d/2}$ to pass from $L^2$ to $W^{1,\infty}$ for $\bm{e}_u^n$. For $\dt \bm{e}_u^n$ the corresponding costs are $h^{-d/2}$ to reach $L^\infty$ and $h^{-1}$ to reach $H^1$. Each product is bounded. Adding the Stokes reference fields gives
\begin{equation}\label{eq:compat-lower-regularity}
 \max_{0\le n\le N}\|\uvec_h^n\|_{W^{1,\infty}}\le M_u,\qquad
 \max_{1\le n\le N}\|\vvec_h^n\|_\infty\le M_v,\qquad
 \tau\sum_{n=1}^N\|\nabla \vvec_h^n\|^2\le K_v .
\end{equation}

\emph{Differenced momentum and acceleration.}
For $n\ge1$, the once-differenced momentum equation is
\begin{equation}\label{eq:differenced-momentum-budget}
\begin{aligned}
 (\wvec_h^n,\bm{z}_h)&+\nu(\nabla \vvec_h^n,\nabla \bm{z}_h)+\mu(\Div \vvec_h^n,\Div \bm{z}_h)-(q_h^n,\Div \bm{z}_h)\\
 &+c(\uvec_h^{n-1},\vvec_h^n,\bm{z}_h)+c(\vvec_h^{n-1},\uvec_h^{n-1},\bm{z}_h)
 =(\dt\fvec^n+\mathbf1_{\{n=1\}}\bm{H}_h^0,\bm{z}_h).
\end{aligned}
\end{equation}
For $n\ge2$ both convection terms follow by differencing. At $n=1$ the last convection term is added to both sides using the definition of $\bm{H}_h^0$. Here $\mathbf1_{\{n=j\}}$ equals one at $n=j$ and zero elsewhere. Taking a second time difference now gives, for $n\ge2$,
\[
\begin{aligned}
 (\dt \wvec_h^n,\bm{z}_h)&+\nu(\nabla \wvec_h^n,\nabla \bm{z}_h)
 +\mu(\Div \wvec_h^n,\Div \bm{z}_h)-(r_h^n,\Div \bm{z}_h)\\
 &+c(\uvec_h^{n-1},\wvec_h^n,\bm{z}_h)+c(\wvec_h^{n-1},\uvec_h^{n-2},\bm{z}_h)\\
 &=(\bm{G}_h^n-\mathbf1_{\{n=2\}}\bm{H}_h^0/\tau,\bm{z}_h),\\
 \eps(\dt r_h^n,s_h)&+(\Div \wvec_h^n,s_h)=0 ,
\end{aligned}
\]
where $(\bm{G}_h^n,\bm{z}_h)=(\dt^2\fvec^n,\bm{z}_h)-2c(\vvec_h^{n-1},\vvec_h^{n-1},\bm{z}_h)$. Since $\|\mathcal C_h(\vvec,\vvec)\|\le C\|\vvec\|_\infty\|\nabla \vvec\|$, the regular force satisfies
\[
 \tau\sum_{n=2}^N\|\bm{G}_h^n\|^2\le
 C\bigl(\|\fvec_{tt}\|_{L^2(0,T;L^2)}^2+M_v^2K_v\bigr).
\]

Write $E_n=\|\wvec_h^n\|^2+\eps\|r_h^n\|^2$. Testing with $\wvec_h^n,r_h^n$ cancels the pressure coupling and $c(\uvec_h^{n-1},\wvec_h^n,\wvec_h^n)$. The remaining convection term satisfies
\[
 2|c(\wvec_h^{n-1},\uvec_h^{n-2},\wvec_h^n)|
 \le \tfrac\mu2\|\Div \wvec_h^{n-1}\|^2+
 C\bigl(\|\nabla\uvec_h^{n-2}\|_\infty+M_u^2/\mu_0\bigr)(E_{n-1}+E_n).
\]
Let $b_n=C(1+\|\nabla\uvec_h^{n-2}\|_\infty+M_u^2/\mu_0)$ with $C$ sufficiently large. By~\eqref{eq:compat-lower-regularity}, $\tau\sum b_n\le C$ and $4\tau b_n\le1$ for small $h$. At $n=2$, multiply the energy identity by $2\tau$ before estimating the impulse. The term $2|(\bm{H}_h^0,\wvec_h^2)|$ is bounded by $\|\wvec_h^2\|^2/4+4\|\bm{H}_h^0\|^2$. Consequently,
\[
\begin{aligned}
 (3/4-\tau b_2)E_2&+2\tau\nu\|\nabla \wvec_h^2\|^2+2\tau\mu\|\Div \wvec_h^2\|^2\\
 &\le(1+\tau b_2)E_1+\tfrac{\mu\tau}{2}\|\Div \wvec_h^1\|^2
                  +\tau\|\bm{G}_h^2\|^2+4\|\bm{H}_h^0\|^2 .
\end{aligned}
\]
The right-hand side is bounded by~\eqref{eq:compat-first-acceleration} and the data estimates. For $n\ge3$, putting $Y_n=E_n+(\mu\tau/2)\|\Div \wvec_h^n\|^2$ yields
\[
 (1-\tau b_n)Y_n\le(1+\tau b_n)Y_{n-1}+\tau\|\bm{G}_h^n\|^2 .
\]
Discrete Gr\"onwall bounds $Y_n$. Summing the energy inequality then absorbs the lagged divergence and gives
\begin{equation}\label{eq:compat-acceleration-bound}
 \max_{1\le n\le N}E_n
 +\tau\sum_{n=1}^N\bigl(\nu\|\nabla \wvec_h^n\|^2+\mu\|\Div \wvec_h^n\|^2\bigr)\le C .
\end{equation}
The first two steps are covered by their individual bounds.

\emph{Unweighted pressure estimate.}
Isolate $(q_h^n,\Div \bm{z}_h)$ in~\eqref{eq:differenced-momentum-budget} and apply inf-sup on $\X_h\times M_h$. Write $\|\bm{F}\|_{-1,h}=\sup_{\bm{z}_h\ne0}|\langle \bm{F},\bm{z}_h\rangle|/\|\nabla \bm{z}_h\|$. For the lagged convection term, integration by parts transfers the derivative to $\bm{z}_h$ and leaves one factor $\Div \vvec_h^{n-1}$. Thus
\[
\begin{aligned}
 \beta_0\|q_h^n\|\le{}&
 C\|\wvec_h^n\|+\|\dt\fvec^n\|_{-1,h}
   +\nu\|\nabla \vvec_h^n\|+C\mu\|\Div \vvec_h^n\|\\
 &+CM_u\bigl(\|\nabla \vvec_h^n\|+\|\vvec_h^n\|
          +\|\vvec_h^{n-1}\|+\|\Div \vvec_h^{n-1}\|\bigr)
 +C\mathbf1_{\{n=1\}}\|\bm{H}_h^0\|.
\end{aligned}
\]
The acceleration estimate~\eqref{eq:compat-acceleration-bound} bounds $\vvec_h^n=\vvec_h^0+\tau\sum_{j=1}^n \wvec_h^j$ in $L^2$. Time averaging gives $\tau\sum_n\|\dt\fvec^n\|_{-1,h}^2\le C\|\fvec_t\|_{L^2(0,T;L^2)}^2$. Squaring and summing the inf-sup inequality, using~\eqref{eq:compat-lower-regularity} and the initial $H^1$ bound on $\vvec_h^0$, proves~\eqref{eq:unweighted-pressure-derivative-assumption} with constants uniform in $\nu$ and $\eps$.
\end{proof}

\subsection{Rank dependence of the pressure error}\label{sect:total-error}
For $\Div\uvec_h^0=0$, define the discarded fraction of the training divergence energy by
\begin{equation}\label{eq:relative-divergence-tail}
 \rho_R=\frac{\sum_{n=0}^N\|\Div\bm{\eta}_{u,R}^n\|^2}
              {\sum_{n=1}^N\|\Div\uvec_h^n\|^2}
       =\frac{\sum_{i>R}\lambda_i\|\Div\bm{\phi}_i\|^2}
              {\sum_{i=1}^{r_*}\lambda_i\|\Div\bm{\phi}_i\|^2},
\end{equation}
with $\rho_R=0$ when the denominator vanishes.
\begin{corollary}[Relative divergence tail]\label{cor:pressure-relative-tail}
Under the assumptions of Theorem~\ref{thm:rom} and Proposition~\ref{prop:temporal-tail}, let $\Div\uvec_h^0=0$, $\uvec_R^0=P_R\uvec_h^0$, and $\widetilde p_R^0=p_h^0$. Then $0\le\rho_R\le1$, and
\begin{equation}\label{eq:relative-tail-exact-budget}
 \eps^{-1}\T_D\le\frac{\tau}{\eps}\sum_{n=0}^N\|\Div\bm{\eta}_{u,R}^n\|^2
               =\eps\rho_R B_{p,h}.
\end{equation}
In particular,
\begin{align}\label{eq:conditional-relative-tail}
 &\max_n\bigl(\|\uvec_h^n-\uvec_R^n\|^2+
                 \eps\|p_h^n-\widetilde p_R^n\|^2\bigr) \le C\bigl(\max_n\|\bm{\eta}_{u,R}^n\|^2+\T_{H,a}
                                      +\eps\rho_R B_{p,h}\bigr).
\end{align}
With the compatible start and on the resolution family of Theorem~\ref{thm:pressure-derivative-uniform}, the last term satisfies $\eps\rho_R B_{p,h}\le C_p\eps\rho_R$.
\end{corollary}
\begin{proof}
At $R=0$, the spectral formula~\eqref{eq:temporal-tail} gives the total divergence energy, which equals $\eps^2\sum_{n=1}^N\|\dt p_h^n\|^2$ by the AC update. Multiplying by $\rho_R$ recovers the spectral tail at rank $R$, including the case of zero total energy. Removing the initial column gives the precise difference
\[
 \T_D/\eps=\eps\rho_R B_{p,h}-(\tau/\eps)\|\Div(I-P_R)\uvec_h^0\|^2 .
\]
The prescribed initial fields give $\bm{\xi}^0=0$ and $\xi_p^0=0$. Apply Theorem~\ref{thm:rom} at each time level. Velocity orthogonality and the affine pressure decomposition~\eqref{eq:affine-pressure-error} then give~\eqref{eq:conditional-relative-tail}.
\end{proof}
The fraction $\rho_R$ decreases to zero along nested exact POD spaces. A threshold on velocity energy alone does not control the weights $\|\Div\bm{\phi}_i\|^2$. On the uniform family, divergence truncation contributes $O(\sqrt{\eps\rho_R})$ to the weighted norm and $O(\sqrt{\rho_R})$ to the unweighted pressure bound. The entire weighted error is $O(\sqrt\eps)$ when $\max_n\|\bm{\eta}_{u,R}^n\|$ and $\sqrt{\T_{H,a}}$ are both $O(\sqrt\eps)$. By the triangle inequality, the order-$k$ full-order estimate with compatible initialization in Section~\ref{sect:mesh-derivative-closure} adds $O(h^k+\tau+\eps)$ in the weighted norm when the reference is the continuous solution. For other training trajectories~\eqref{eq:relative-tail-exact-budget} retains their measured $B_{p,h}$. A later prediction interval requires its own bounds.

\begin{remark}[Comparison with the AC-ROM projection term]\label{rem:acrom-angle-comparison}
For an independently trained pressure basis, the estimate of DeCaria et al.~\cite[Lemma~5.9 and Theorem~5.11]{decaria} contains
$(\alpha^2/\eps)\tau\sum_n\|\nabla(\uvec(t_n)-P_R\uvec(t_n))\|^2$.
Here $\alpha$ is the cosine of the smallest principal angle between the velocity-divergence and pressure spaces. With $Q_R=\Div\X_R\ne\{0\}$ this cosine is one. Estimate~\eqref{eq:relative-tail-exact-budget} uses the time differences of the full-order pressure and the fraction $\rho_R$ of discarded training divergence. It therefore controls the projection term without requiring a small angle factor. The estimates concern different reference fields, the continuous velocity in AC-ROM and the discrete trajectory here.
\end{remark}

\section{Numerical experiments}\label{NumExp}
The two-dimensional manufactured solutions test full-order convergence, POD truncation and the effect of grad-div stabilization. With compatible initialization, we evaluate the pressure-derivative norm bounded in Theorem~\ref{thm:pressure-derivative-uniform} and check the divergence-tail identity of Corollary~\ref{cor:pressure-relative-tail} on the same trajectories. The three-dimensional cylinder benchmark asks how well the reduced model predicts velocity and pressure after training, using the generating full-order trajectory as the reference. FreeFEM~\cite{FreeFEM} computes the full-order fields and Python the mass-weighted POD and reduced solutions. All reduced pressure errors use the complete affine field with the reference gauge.

\subsection{Full-order convergence}\label{sec:fom-accuracy}
We use continuous $P_2$ velocity and discontinuous $P_1$ pressure on barycentrically refined $n\times n$ square grids. With $g(s)=\sin^2(\pi s)$, the manufactured solution has velocity $a(t)(g(x)g'(y),-g'(x)g(y))/\pi$ and pressure $b(t)\cos(\pi x)\cos(\pi y)$. We use incompressible momentum forcing and a homogeneous AC equation. The solver interpolates both initial fields and subtracts the pressure mean. These runs measure discretization trends with interpolated initial data. Theorem~\ref{thm:fom} uses a Stokes-projected start. For interval errors we write
\begin{equation}\label{eq:interval-norm-num}
 \|z\|_I^2=\tau\sum_{t_j\in I}\|z^j\|_{L^2}^2,\qquad
 E_u=\|\uvec-\uvec_{\rm ref}\|_I,\qquad E_{p,\eps}=\sqrt\eps\,\|p-p_{\rm ref}\|_I .
\end{equation}
Here $\uvec,p$ are the computed fields. The unweighted pressure error is $E_p^{\mathrm{unw}}(I)=E_{p,\eps}(I)/\sqrt\eps$. Each sum uses the right endpoints in $I$.

\begin{table}[tbp]\centering\small
\caption{Full-order errors at the final time. The reference $(\uvec,p)$ is the analytical solution for mesh refinement (top) and the solution at time step $\tau/2$ on the same mesh for time refinement (bottom). Rates are $\log_2(e_{\rm coarse}/e_{\rm fine})$.}\label{tab:num-rates}
\setlength{\tabcolsep}{3pt}
\begin{tabular}{@{}lcrrrrrr@{}}\toprule
 & Level & $\norm{\uvec-\uvec_h}$ & Rate & $\norm{\nabla(\uvec-\uvec_h)}$ & Rate & $\norm{p-p_h}$ & Rate\\\midrule
$n$ & 8 & 5.962e-03 & -- & 4.120e-01 & -- & 1.273e-02 & --\\
 & 16 & 8.603e-04 & 2.79 & 1.226e-01 & 1.75 & 4.023e-03 & 1.66\\
 & 32 & 1.137e-04 & 2.92 & 3.312e-02 & 1.89 & 1.147e-03 & 1.81\\
 & 64 & 1.445e-05 & 2.98 & 8.482e-03 & 1.97 & 2.995e-04 & 1.94\\
\midrule
$\tau$ & 0.01 & 1.311e-03 & -- & 1.008e-02 & -- & 2.136e-03 & --\\
 & 0.005 & 6.505e-04 & 1.01 & 5.013e-03 & 1.01 & 1.062e-03 & 1.01\\
 & 0.0025 & 3.240e-04 & 1.01 & 2.500e-03 & 1.00 & 5.299e-04 & 1.00\\
 & 0.00125 & 1.617e-04 & 1.00 & 1.248e-03 & 1.00 & 2.648e-04 & 1.00\\
\bottomrule\end{tabular}\end{table}
With $\nu=10^{-2}$ and $\mu=1$, we vary one parameter at a time (Tables~\ref{tab:num-rates} and~\ref{tab:fom-epsilon}). For spatial convergence, $a=b=1$, $n=8,16,32,64$, $\tau=\eps=0.002$, and $T=0.1$. For temporal convergence, $a=1+0.2\sin(2\pi t)$ and $b=1$. We compare consecutive time steps from $0.01$ to $0.000625$ at $T=0.2$ on the same $n=24$ grid with $\eps=10^{-3}$. For the compressibility test we retain $a$, take $b=1+0.3\sin(2\pi t)$, and halve $\eps$ from $0.02$ to $0.0025$ at $n=32$, $\tau=0.00025$, and $T=0.1$. The final-time velocity $L^2$ rate approaches three, exceeding the second-order energy bound. The final gradient and unweighted pressure rates approach two. The temporal rates measure self-convergence on the fixed mesh. Neither test measures the entire energy norm of Theorem~\ref{thm:fom}.

Each interval norm in Table~\ref{tab:fom-epsilon} is bounded by $\sqrt{T}$ times the corresponding maximum-in-time error. Theorem~\ref{thm:fom} thus gives $C\sqrt{T}(h^2+\tau+\eps)$ under its hypotheses. As $\eps$ is halved, the velocity rates are $0.62$, $0.97$ and $1.04$, approaching first order over the last two halvings. The weighted pressure rates are $1.25$, $1.34$ and $1.15$. Both of them imply the first order convergent rate on $\eps$.

\begin{table}[tbp]\centering\small
\setlength{\tabcolsep}{3pt}
\caption{Errors against the incompressible solution on $(0,0.1]$ at $n=32$ and $\tau=0.00025$. Pressure is weighted by $\sqrt{\eps}$.}\label{tab:fom-epsilon}
\begin{tabular}{rrrrr}\toprule
$\eps$ & $E_u$ & Rate & $E_{p,\eps}$ & Rate\\\midrule
0.02 & 1.100e-03 & -- & 1.234e-03 & --\\
0.01 & 7.136e-04 & 0.62 & 5.197e-04 & 1.25\\
0.005 & 3.638e-04 & 0.97 & 2.057e-04 & 1.34\\
0.0025 & 1.775e-04 & 1.04 & 9.246e-05 & 1.15\\
\bottomrule\end{tabular}\end{table}

\subsection{POD training and independent prediction}\label{sec:pod-convergence}
A single spatial velocity profile offers little variation in the snapshot rank. To test how the error changes with $R$, we use the three streamfunctions
\[
 \psi_{kl}(x,y)=\frac{\sin^2(k\pi x)\sin^2(l\pi y)}{\max(k,l)\pi},
 \qquad (k,l)=(1,1),(2,1),(1,2).
\]
Set
\begin{align*}
 \psi(t)&=0.8\sin(\pi t)\psi_{11}
       +0.2\sin(2\pi t)\psi_{21}+0.15\sin(3\pi t)\psi_{12},\\
 \uvec&=(\partial_y\psi,-\partial_x\psi),\\
 p&=(1+0.3\sin(2\pi t))\cos(\pi x)\cos(\pi y)
       +0.2\cos(3\pi t)\cos(2\pi x)\cos(\pi y).
\end{align*}
With $n=12$, $\nu=10^{-3}$, $\mu=1$, and $\tau=0.00125$, all 401 FOM states on $[0,0.5]$ enter the uncentered velocity POD with equal weights. The initial velocity vanishes and $p_h^0$ is the $L^2$ projection of the analytical pressure. Here~\eqref{eq:relative-tail-exact-budget} applies with the measured $B_{p,h}$. The compatible solve~\eqref{eq:compat-initial-momentum} is tested separately in Section~\ref{sec:compatible-pressure-validation}. Each ROM starts with this entire pressure and continues to $t=1$ without a restart. The numerical velocity ranks at $\eps=10^{-3},10^{-6}$ are 48 and 26 at relative singular-value threshold $10^{-12}$. In both cases $\dim Q_R=R$ at every tested rank.

\begin{figure}[tbp]\centering
\includegraphics[width=.88\linewidth]{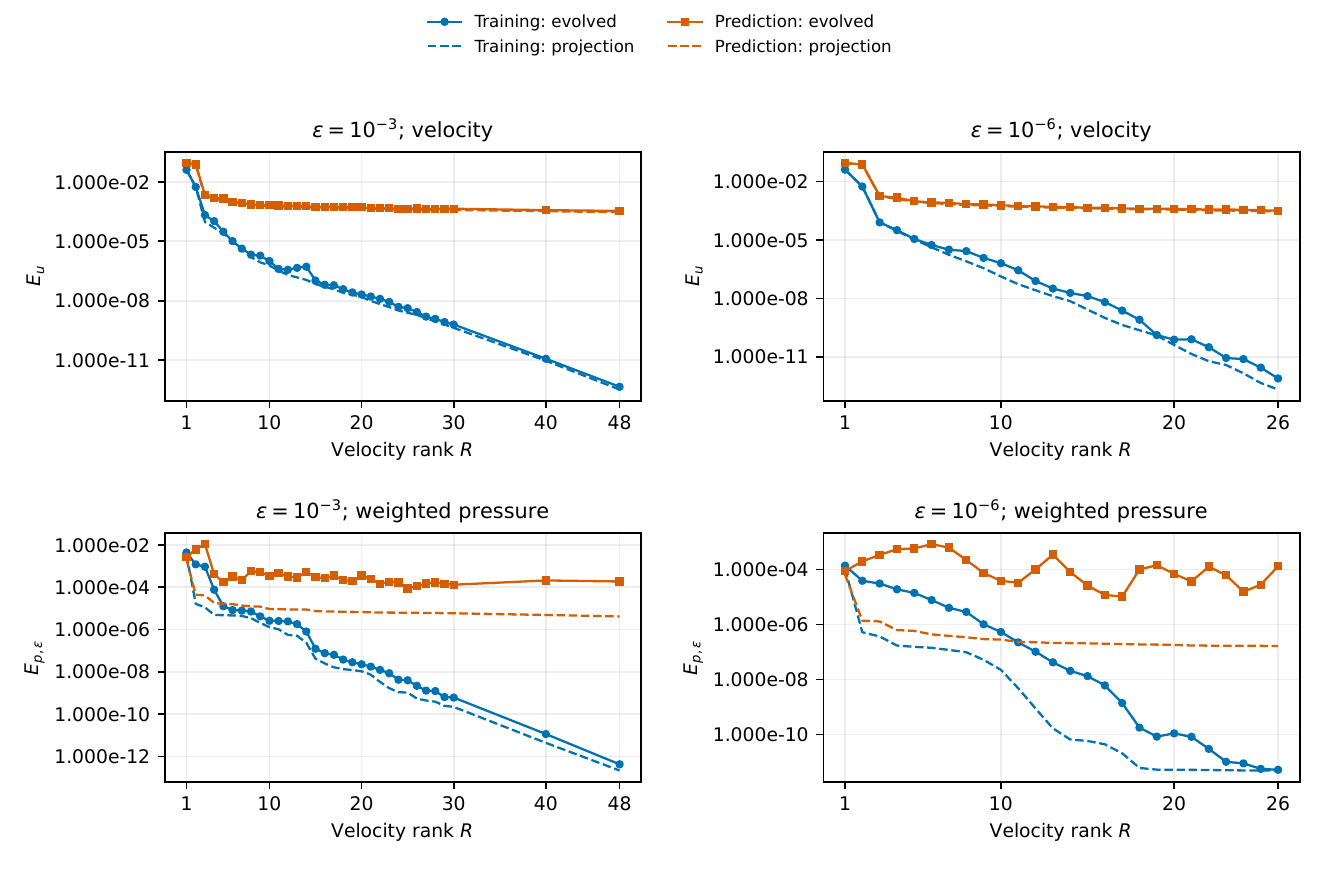}
\caption{Training $(0,0.5]$ and prediction $(0.5,1]$ against the generating FOM. Solid curves give the errors of the evolved solution in~\eqref{eq:interval-norm-num}. Dashed curves use the best $L^2$ projections into the same velocity and affine pressure spaces.}\label{fig:pod-mode-convergence}
\end{figure}

Figure~\ref{fig:pod-mode-convergence} compares the advanced ROM with the best approximants $P_R\uvec_h^j$ and $p_h^0+P_Q(p_h^j-p_h^0)$. During prediction, the FOM is used only to evaluate errors.

On $(0,0.5]$ at $\eps=10^{-3}$, increasing $R$ from 4 to 30 reduces $(E_u,E_{p,\eps})$ from $(1.050\times10^{-4},7.679\times10^{-5})$ to $(6.230\times10^{-10},6.036\times10^{-10})$ (Figure~\ref{fig:pod-mode-convergence}). Over the independent prediction interval $(0.5,1]$ at $\eps=10^{-6}$, increasing $R$ from 10 to 26 lowers $E_u$ from $6.057\times10^{-4}$ to $3.200\times10^{-4}$, while $E_{p,\eps}$ rises from $3.889\times10^{-5}$ to $1.333\times10^{-4}$. The best affine pressure projection remains more accurate than the evolved pressure. By~\eqref{eq:total-pressure-accumulation}, pressure accumulates the divergence error from the start of the trajectory, including during training. Table~\ref{tab:pressure-tail-prediction} quantifies this distinction at $R=20$. Write $\mathcal C_R^j=\tau\sum_{i=1}^j\Div(\uvec_h^i-\uvec_R^i)$. Since both pressures start from $p_h^0$, the independently reconstructed error satisfies
\[
 E_{p,\eps}(I)=\|\mathcal C_R\|_I/\sqrt\eps .
\]
The cumulative sum starts at zero in time even when its norm is taken on $I=(0.5,1]$. Across 88 matched-step trajectories, reconstructing the pressure difference from velocity yields a maximum discrepancy of $1.620\times10^{-10}$ in the pressure mass norm.

\begin{table}[htb!]\centering\small
\caption{Training divergence tail and independent prediction at $R=20$, $\nu=10^{-3}$, $\mu=1$. On $I=(0.5,1]$, errors are measured against the generating FOM, and $\T_D(I)$ is the projection-tail sum on $I$.}
\label{tab:pressure-tail-prediction}
\begin{tabular}{rrrrrr}\toprule
$\eps$ & $\T_D^{\mathrm{train}}/\eps$ & $\T_D(I)/\eps$
 & $\|\mathcal C_R\|_I$ & $E_{p,\eps}(I)$ & $E_p^{\mathrm{unw}}(I)$\\\midrule
$10^{-2}$ & 2.940e-13 & 2.360e-04 & 3.410e-05 & 3.410e-04 & 3.410e-03\\
$10^{-3}$ & 5.980e-11 & 2.250e-04 & 1.120e-05 & 3.550e-04 & 1.120e-02\\
$10^{-6}$ & 1.680e-14 & 1.070e-02 & 6.960e-08 & 6.960e-05 & 6.960e-02\\
\bottomrule\end{tabular}
\end{table}

\begin{figure}[!htb]\centering
\includegraphics[width=\linewidth]{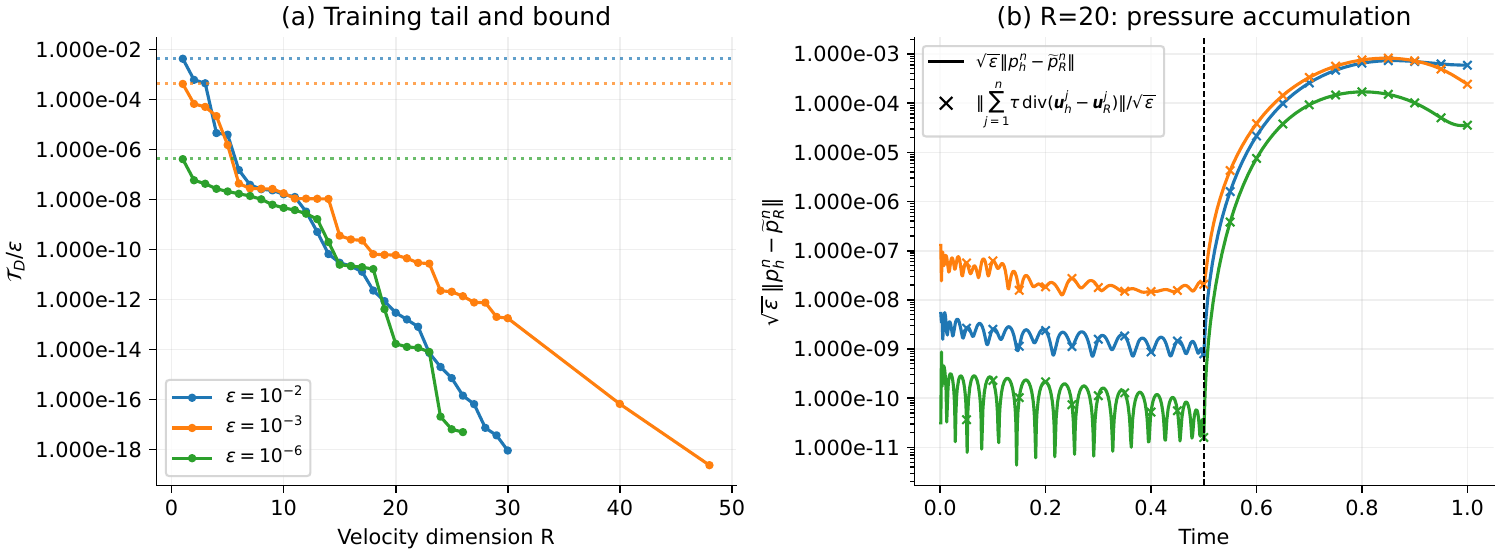}
\caption{Training divergence tails and measured budgets $\eps B_{p,h}$ (denoted $\eps C_{p,h}^{\rm train}$ in the plot, left). Weighted pressure error and its reconstruction from accumulated velocity divergence at $R=20$ (right). The vertical line marks the beginning of prediction.}
\label{fig:pressure-tail-accumulation}
\end{figure}

On the training interval the measured unweighted budgets $\tau\sum_j\|\dt p_h^j\|^2$ are $0.4560$, $0.4539$, and $0.4443$ for $\eps=10^{-2},10^{-3},10^{-6}$. The corresponding discarded fractions $\rho_{20}$ are $6.44\times10^{-11}$, $1.32\times10^{-7}$, and $3.78\times10^{-8}$. Here $\uvec_h^0=0$ removes the initial residual exactly. For example, at $\eps=10^{-2}$, $\eps\rho_{20}B_{p,h}\simeq2.94\times10^{-13}$, the training value in Table~\ref{tab:pressure-tail-prediction}. The prediction tails are much larger at the same rank. They involve velocity fields outside the snapshot ensemble. In particular, the unweighted prediction pressure error increases as $\eps$ decreases even though the cumulative divergence error decreases (Table~\ref{tab:pressure-tail-prediction}). Figure~\ref{fig:pressure-tail-accumulation} compares the directly evolved pressure with the cumulative reconstruction over the whole trajectory.

\subsection{Compatible initialization and the divergence tail}\label{sec:compatible-pressure-validation}
We replace the leading streamfunction amplitude $0.8\sin(\pi t)$ by $0.8\cos(\pi t)$ to give a nonzero initial velocity. We start from the divergence-free Stokes projection and the compatible pressure of~\eqref{eq:compat-initial-momentum}. The 27 runs use $\mu=1$, $T=0.2$, $n\in\{8,12,16\}$, $\nu\in\{10^{-2},10^{-3},10^{-5}\}$, $\tau=0.05n^{-2}$, and $\eps=\kappa n^{-2}$ with $\kappa\in\{1,10^{-2},10^{-4}\}$. With $h=\sqrt2/n$ and $d=k=2$, the ratios $\tau/h^2=0.025$ and $\eps/h^2=\kappa/2$ follow the resolution family~\eqref{eq:mesh-derivative-coupling}. Table~\ref{tab:compatible-pressure-budget} measures the unweighted $B_{p,h}$ of Theorem~\ref{thm:pressure-derivative-uniform} (denoted $C_{p,h}$ in the plots). With $E_j=\|\wvec_h^j\|^2+\eps\|r_h^j\|^2$ and $d_j=\nu\|\nabla \wvec_h^j\|^2+\mu\|\Div \wvec_h^j\|^2$, the diagnostics $\mathcal S_h=E_1+\tau d_1$ and $\mathcal A_h=\max_j E_j+\tau\sum_{j=1}^N d_j$ are the left-hand sides of~\eqref{eq:compat-first-acceleration} and~\eqref{eq:compat-acceleration-bound}, respectively ($1\le j\le N$).

\begin{table}[htb!]\centering\small
\setlength{\tabcolsep}{4pt}
\caption{Compatible-start pressure-derivative budgets for the 27 combinations $\tau=0.05n^{-2}$, $\eps=\kappa n^{-2}$. The last two columns are maxima over the three viscosities.}
\label{tab:compatible-pressure-budget}
\begin{tabular}{@{}rrrrrrr@{}}\toprule
& & \multicolumn{3}{c}{$B_{p,h}$} & &\\
\cmidrule(lr){3-5}
$n$ & $\kappa$ & $\nu=10^{-2}$ & $\nu=10^{-3}$ & $\nu=10^{-5}$ & $\max_\nu\mathcal S_h$ & $\max_\nu\mathcal A_h$\\\midrule
8 & $1$ & 2.207e-01 & 2.223e-01 & 2.223e-01 & 1.143e+02 & 1.608e+02\\
8 & $10^{-2}$ & 2.160e-01 & 2.158e-01 & 2.156e-01 & 1.078e+02 & 1.467e+02\\
8 & $10^{-4}$ & 2.122e-01 & 2.120e-01 & 2.118e-01 & 9.039e+01 & 1.345e+02\\
12 & $1$ & 2.281e-01 & 2.297e-01 & 2.299e-01 & 1.529e+02 & 2.123e+02\\
12 & $10^{-2}$ & 2.160e-01 & 2.160e-01 & 2.159e-01 & 1.468e+02 & 1.993e+02\\
12 & $10^{-4}$ & 2.123e-01 & 2.122e-01 & 2.121e-01 & 1.294e+02 & 1.805e+02\\
16 & $1$ & 2.296e-01 & 2.308e-01 & 2.310e-01 & 1.884e+02 & 2.601e+02\\
16 & $10^{-2}$ & 2.160e-01 & 2.161e-01 & 2.160e-01 & 1.822e+02 & 2.473e+02\\
16 & $10^{-4}$ & 2.123e-01 & 2.123e-01 & 2.122e-01 & 1.660e+02 & 2.296e+02\\
\bottomrule\end{tabular}
\end{table}

The two orthogonal pressure modes give $\int_0^{0.2}\|p_t\|^2\,dt\simeq0.2123$. The discrete budgets range from $0.2118$ to $0.2310$. The maxima of $\mathcal S_h$ and $\mathcal A_h$ still increase across these meshes.

\begin{figure}[tbp]\centering
\includegraphics[width=.89\linewidth]{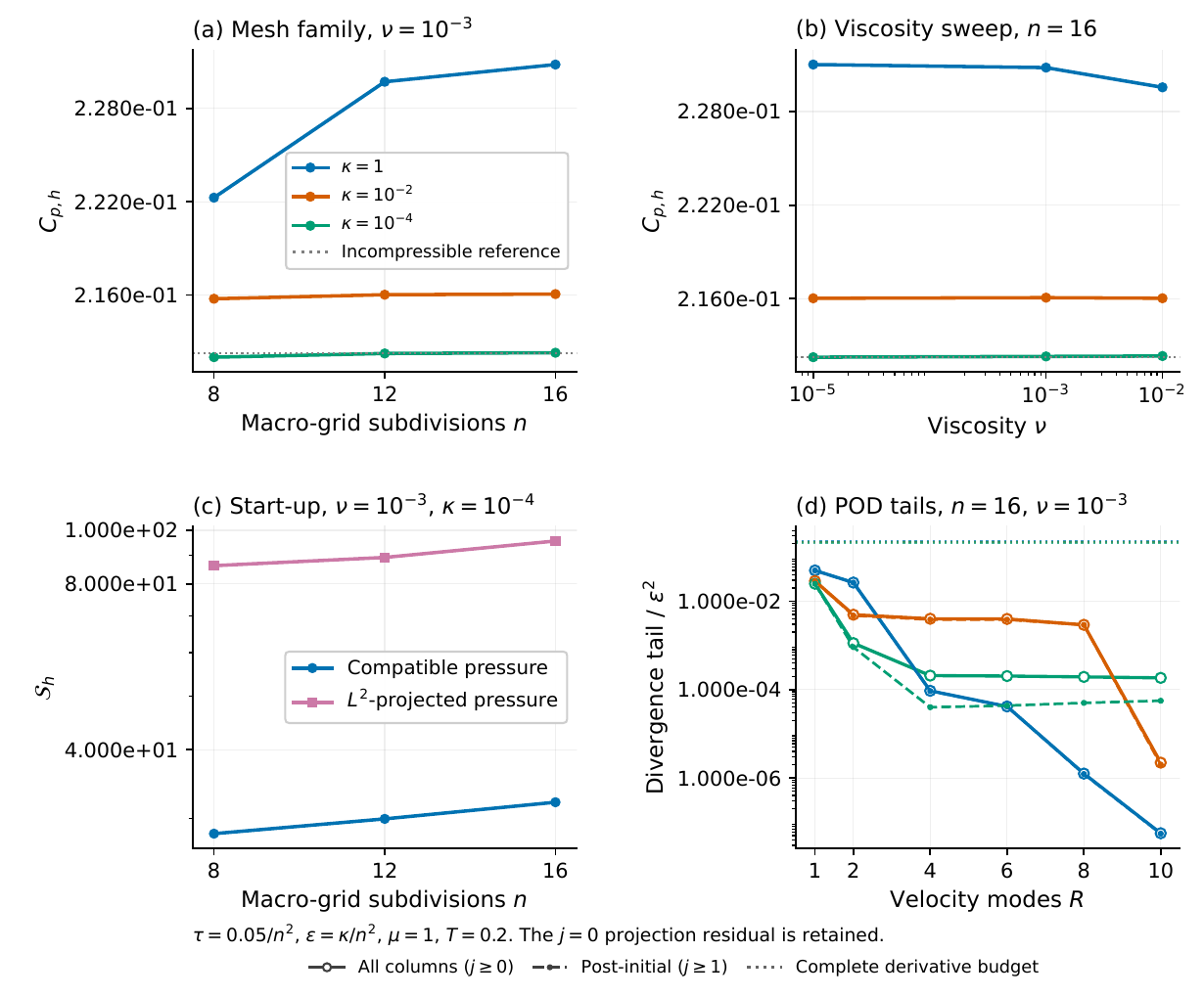}
\caption{Compatible-start pressure budgets and POD divergence tails. The dotted lines in the top panels give the analytical pressure budget. The lower panels compare start-up budgets and distinguish the complete snapshot tail from the positive-time tail.}\label{fig:compatible-pressure-validation}
\end{figure}

Six controls at $\nu=10^{-3}$ isolate the roles of time resolution and initialization. At $n=12$, halving $\tau$ changes $B_{p,h}$ from $(0.2297,0.2160,0.2122)$ to $(0.2303,0.2188,0.2123)$ for $\kappa=1,10^{-2},10^{-4}$, respectively. For $\kappa=10^{-4}$, substituting the $L^2$ projection of $p(0)$ for the compatible pressure, with the same initial velocity and $\vvec_h^0$, increases $\mathcal S_h$ from $(28.18,29.97,32.13)$ to $(86.30,89.32,95.67)$ at $n=8,12,16$ (panel (c) of Figure~\ref{fig:compatible-pressure-validation}). Its effect on $B_{p,h}$ falls from $8.15\%$ to $0.58\%$ between the coarsest and finest meshes.

With every time level included in the POD, we test~\eqref{eq:relative-tail-exact-budget}. The nonzero divergence-free initial velocity can leave a nonzero projected divergence residual, giving
\[
  \frac{\T_D}{\eps^2}\le
  \frac{\tau}{\eps^2}\sum_{j=0}^N\|\Div(I-P_R)\uvec_h^j\|^2
  =\rho_R B_{p,h}\le B_{p,h} .
\]
Figure~\ref{fig:compatible-pressure-validation} shows the distinction for the computed POD. The largest discrepancy in the temporal identity over the 27 primary trajectories, six controls, and the retained ranks is $4.932\times10^{-12}$ relative to the total snapshot divergence energy. This check includes the roundoff contribution of the initial divergence. This discrepancy tests the temporal identity. The values of $B_{p,h}$ in Table~\ref{tab:compatible-pressure-budget} test the pressure-derivative bound on the sampled family. An $O(\sqrt\eps)$ rate for the total ROM error would also require control of the other projection terms in~\eqref{eq:conditional-relative-tail}.

\subsection{Effect of grad-div stabilization}\label{sec:stabilization}
The full-order estimate assumes $\mu\ge\mu_0>0$. Table~\ref{tab:num-mu-pairs} compares $\mu=1$ with the control $\mu=0$ for the single-profile solution of the compressibility test. Across the four viscosities, $\mu=1$ at $\eps=10^{-2}$ reduces $E_u$ by $5.8$--$12.0\%$, $E_{p,\eps}$ by $17.7$--$26.7\%$, and $D_{\max}$ by $47.9$--$49.3\%$. Percentages are computed as $100(1-X_{\mu=1}/X_{\mu=0})$ from unrounded errors. At $\eps=10^{-6}$ the pressure reduction is only $0.30$--$0.67\%$, with $\tau/\eps=100$ already in the velocity equation. At $\nu=10^{-3}$, $\eps=10^{-2}$ the pressure reduction persists on doubling $n$ ($6.817\times10^{-4}$ to $5.151\times10^{-4}$) or halving $\tau$ ($7.084\times10^{-4}$ to $5.265\times10^{-4}$).

\begin{table}[tbp]\centering\small
\caption{Full-order stabilization on the $n=16$ grid at $\tau=10^{-4}$ and $T=0.2$. Each pair of columns reports $\mu=0$ and $\mu=1$. Here $D_{\max}=\max_{1\le j\le N}\|\Div\uvec_h^j\|$.}\label{tab:num-mu-pairs}
\setlength{\tabcolsep}{3pt}
\begin{tabular}{@{}ccrrrrrr@{}}\toprule
 & & \multicolumn{2}{c}{$E_u$} & \multicolumn{2}{c}{$E_{p,\eps}$} & \multicolumn{2}{c}{$D_{\max}$}\\
\cmidrule(lr){3-4}\cmidrule(lr){5-6}\cmidrule(l){7-8}
$\eps$ & $\nu$ & $\mu=0$ & $\mu=1$ & $\mu=0$ & $\mu=1$ & $\mu=0$ & $\mu=1$\\\midrule
$10^{-2}$ & $10^{-2}$ & 1.094e-03 & 9.632e-04 & 6.868e-04 & 5.650e-04 & 5.888e-02 & 3.070e-02\\
 & $10^{-3}$ & 1.227e-03 & 1.091e-03 & 7.039e-04 & 5.260e-04 & 6.025e-02 & 3.062e-02\\
 & $10^{-4}$ & 1.558e-03 & 1.448e-03 & 7.155e-04 & 5.258e-04 & 6.039e-02 & 3.061e-02\\
 & $10^{-5}$ & 1.711e-03 & 1.611e-03 & 7.183e-04 & 5.268e-04 & 6.041e-02 & 3.061e-02\\
\midrule
$10^{-3}$ & $10^{-2}$ & 4.407e-04 & 4.376e-04 & 9.010e-05 & 7.372e-05 & 4.997e-02 & 3.000e-02\\
 & $10^{-3}$ & 6.925e-04 & 6.898e-04 & 7.604e-05 & 4.537e-05 & 5.061e-02 & 2.991e-02\\
 & $10^{-4}$ & 1.179e-03 & 1.178e-03 & 7.802e-05 & 4.663e-05 & 5.068e-02 & 2.990e-02\\
 & $10^{-5}$ & 1.378e-03 & 1.376e-03 & 7.900e-05 & 4.802e-05 & 5.069e-02 & 2.990e-02\\
\midrule
$10^{-6}$ & $10^{-2}$ & 4.287e-04 & 4.287e-04 & 2.517e-06 & 2.509e-06 & 1.484e-03 & 1.470e-03\\
 & $10^{-3}$ & 6.844e-04 & 6.844e-04 & 1.675e-06 & 1.664e-06 & 1.452e-03 & 1.438e-03\\
 & $10^{-4}$ & 1.175e-03 & 1.175e-03 & 1.704e-06 & 1.693e-06 & 1.449e-03 & 1.435e-03\\
 & $10^{-5}$ & 1.374e-03 & 1.374e-03 & 1.742e-06 & 1.731e-06 & 1.449e-03 & 1.435e-03\\
\bottomrule\end{tabular}\end{table}

For the three-profile flow we compare ACM--POD with the independent pressure POD of AC-ROM~\cite{decaria}, retaining the complete initial pressure in both. Native ACM--POD uses $\mu=1$ in the FOM and ROM, and native affine AC-ROM uses $\mu=0$ in both. Table~\ref{tab:eps01-native} uses the common analytical solution over $(0.5,1]$ to compare the two native methods. At $\nu=10^{-3}$, $\eps=10^{-2}$, and $\tau=0.00125$, ACM--POD has smaller velocity and weighted-pressure errors at each of $R=10,20,30$. For example, at $R=20$ its weighted-pressure error is $7.910\times10^{-4}$ against $1.136\times10^{-3}$ for affine AC-ROM, a reduction of $30.35\%$. The corresponding velocity and maximum-divergence reductions are $3.83\%$ and $24.04\%$.

\begin{table}[htb!]\centering\small
\caption{Native ACM--POD and affine AC-ROM at $\eps=10^{-2}$, $\nu=10^{-3}$, and $\tau=0.00125$. Errors use the common analytical solution on $(0.5,1]$. $D_{\max}$ is the maximum divergence on $[0,1]$ and $D_{\rm pred}$ is its prediction RMS.}\label{tab:eps01-native}
\setlength{\tabcolsep}{3pt}
\begin{tabular}{rlrrrr}\toprule
$R$ & Method & $E_u$ & $E_{p,\eps}$ & $D_{\max}$ & $D_{\rm pred}$\\\midrule
10 & ACM--POD & 2.706e-03 & 9.056e-04 & 1.428e-02 & 9.678e-03\\
10 & Affine AC-ROM & 2.944e-03 & 1.476e-03 & 1.881e-02 & 1.004e-02\\
\midrule
20 & ACM--POD & 2.597e-03 & 7.910e-04 & 1.429e-02 & 9.681e-03\\
20 & Affine AC-ROM & 2.701e-03 & 1.136e-03 & 1.881e-02 & 1.002e-02\\
\midrule
30 & ACM--POD & 2.569e-03 & 7.587e-04 & 1.429e-02 & 9.677e-03\\
30 & Affine AC-ROM & 2.615e-03 & 9.614e-04 & 1.881e-02 & 1.000e-02\\
\bottomrule\end{tabular}\end{table}

The native comparison changes both the snapshots and the reduced equations. When the stabilized snapshots and spaces are fixed, increasing only the online ACM--POD coefficient from 0 to 1 reduces maximum divergence by $24.04\%$ and velocity error by $1.31\%$ at $R=20$.

\subsection{Prediction of three-dimensional flow past a cylinder}\label{sec:three-dimensional}
We test whether ACM--POD predicts the cylinder wake beyond the snapshot interval at $Re=100$. The cylinder spans a $2.2\times0.41\times0.41$ channel. Its cross-section, centered at $(0.2,0.2)$ with radius $0.05$, is approximated by a 12-gon. We prescribe a bi-parabolic inlet profile of unit mean, no slip on the solid surfaces and zero stabilized traction at the outlet, which fixes the pressure level. The $P_3/P_2^{\rm disc}$ Scott--Vogelius mesh contains 8352 tetrahedra after Alfeld refinement. The FOM starts from rest with $\nu=10^{-3}$, $\eps=10^{-6}$, $\mu=1$ and $\tau=0.005$.

We train on $[4,7]$, use the first training velocity as the fixed lifting and retain the complete initial pressure. The pressure increment space has dimension $\dim Q_R^\ell=R+1$. We continue the reduced trajectory through $I=(7,10]$ without restarting at $t=7$. This independent prediction with nonhomogeneous boundary data tests the method beyond the training-interval estimate of Corollary~\ref{cor:pressure-relative-tail}.

\begin{figure}[tbp]\centering
\includegraphics[width=\linewidth]{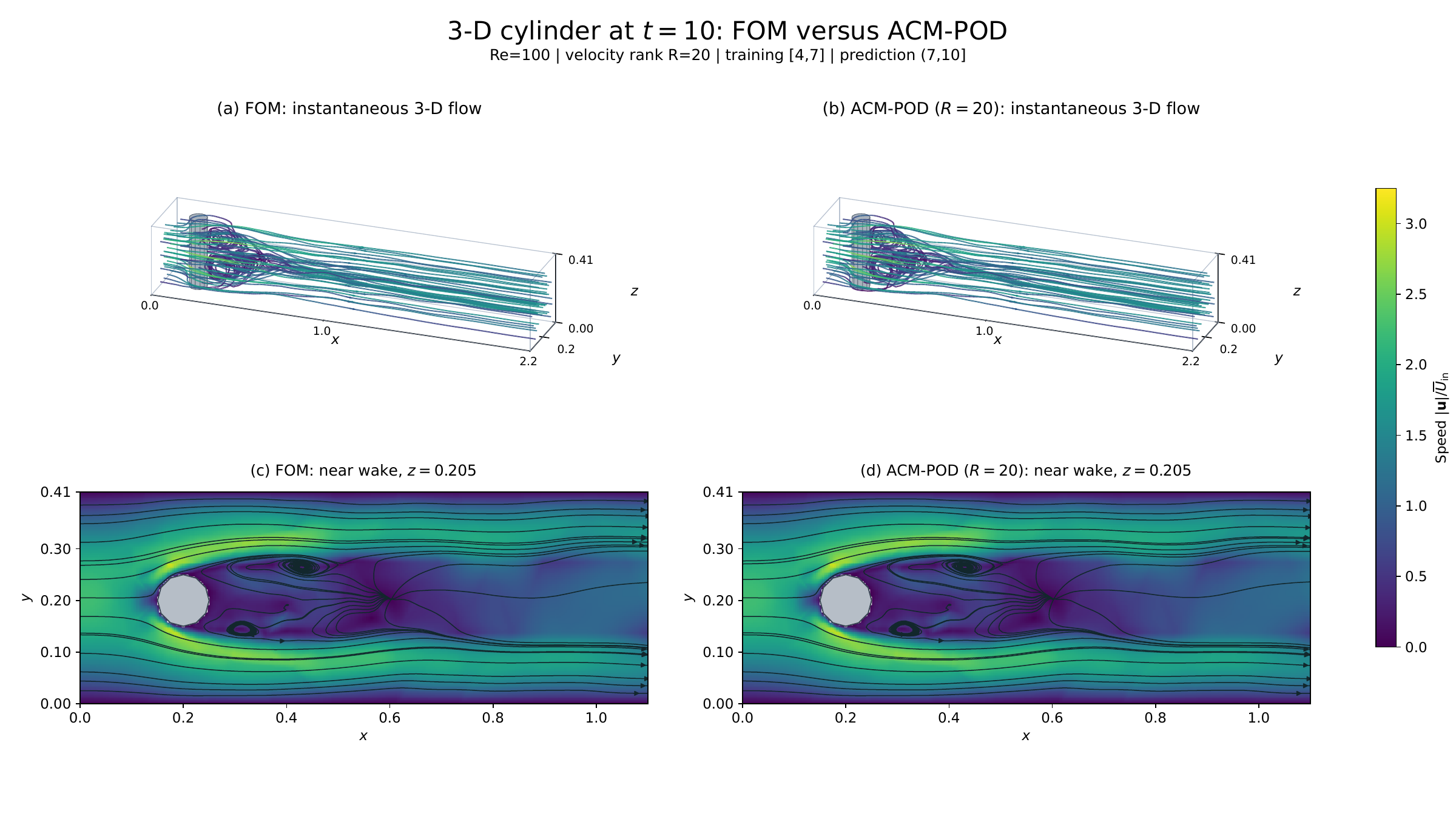}
\caption{Cylinder wake at $t=10$ in the FOM (left) and ACM--POD with $R=20$ (right). The upper panels show instantaneous three-dimensional streamlines and the lower panels show the near wake at $z=0.205$. Color denotes speed relative to the mean inlet speed.}\label{fig:num-three-d}
\end{figure}

\begin{table}[tbp]\centering\small
\caption{Cylinder prediction on $I=(7,10]$. Percentages give relative mass-norm errors $\|z_R-z_h\|_I/\|z_h\|_I$ against the generating FOM. The last column gives the absolute weighted pressure error from~\eqref{eq:interval-norm-num}.}\label{tab:num-three-d}
\begin{tabular}{@{}rrrr@{}}\toprule
$R$ & Velocity (\%) & Pressure (\%) & $E_{p,\eps}$\\\midrule
 4 & 2.211  & 42.41 & 1.377e-04\\
 8 & 0.5758 & 5.076 & 1.647e-05\\
12 & 0.4762 & 7.642 & 2.480e-05\\
20 & 0.217  & 3.235 & 1.050e-05\\\bottomrule
\end{tabular}
\end{table}
In Table~\ref{tab:num-three-d} the velocity error decreases at each tested rank. The pressure error rises from $5.076\%$ at $R=8$ to $7.642\%$ at $R=12$, then falls to $3.235\%$ at $R=20$. At this last rank, the relative velocity error is $0.217\%$, and the midplane streamlines reproduce the recirculation immediately downstream of the cylinder at $t=10$ (Figure~\ref{fig:num-three-d}).

\section{Conclusion}\label{conclusion}
Independent grad-div stabilization controls the nonlinear error at both levels. The full-order weighted estimate is uniform in $\nu$ and $\eps$ under Theorem~\ref{thm:fom}. At reduced order, the velocity and gradient bounds of Assumption~\ref{ass:rom-reg} and the local time step restriction keep the stability factor uniform in both parameters.

On the training interval, the pressure-derivative estimate for compatible initial data bounds the total divergence energy by $C_p\eps^2$. For the complete snapshot ensemble, Corollary~\ref{cor:pressure-relative-tail} thus bounds the divergence contribution by $C_p\eps\rho_R$ in the squared error estimate. The velocity projection errors remain. A prediction estimate must also control the divergence error accumulated after the last training snapshot.

We plan to use the evolving velocity and pressure as interface data for parallel-in-time integration and to extend the method to coupled multiphysics models.


\end{document}